\documentclass[a4paper,reqno,12pt]{amsart}
\usepackage[english]{babel}
\usepackage[T1]{fontenc}
\usepackage[utf8]{inputenc}
\usepackage{mathptmx,amsmath,amssymb}
\usepackage{fullpage}
\usepackage{courier}
\usepackage{enumitem,needspace}
\usepackage{hyperref}
\hypersetup{pdftitle={Holder Regularity for Complex Monge-Ampere Equations with Singularities},pdfauthor={Thai Duong Do and Hoang Hiep Pham}}

\newtheorem{theorem}{Theorem}[section]
\theoremstyle{definition}
\newtheorem{definition}[theorem]{Definition}
\theoremstyle{plain}
\newtheorem{lemma}[theorem]{Lemma}
\newtheorem{proposition}[theorem]{Proposition}
\newtheorem{corollary}[theorem]{Corollary}
\newtheorem{remark}{\it Remark\/}
\newtheorem{example}[theorem]{Example}

\makeatletter
\newcommand{\keepleadwith}[1]{\AddToHook{env/#1/begin}{\@beginparpenalty=\@M\relax}}
\keepleadwith{definition}\keepleadwith{theorem}\keepleadwith{corollary}
\keepleadwith{lemma}\keepleadwith{proposition}\keepleadwith{example}
\makeatother

\newcommand{\C}{\mathbb C}
\newcommand{\E}{\mathcal E}
\newcommand{\Ezero}{\mathcal E_0}
\newcommand{\F}{\mathcal F}
\newcommand{\Ea}{\mathcal E^a}
\newcommand{\PSH}{\operatorname{PSH}}
\newcommand{\ddc}{dd^c}
\newcommand{\dist}{\operatorname{dist}}
\newcommand{\loc}{\mathrm{loc}}
\newcommand{\1}{\mathbf 1}

\begin{document}
\author[Thai Duong Do]{Thai Duong Do\textsuperscript{1,2}}
\author[Hoang Hiep Pham]{Hoang Hiep Pham\textsuperscript{1}}

\address{\textsuperscript{1}\,Institute for Artificial Intelligence, VNU University of Engineering and Technology, 144 Xuan Thuy Street, Hanoi, Vietnam}
\address{\textsuperscript{2}\,Department of Mathematics, National University of Singapore, 10 Lower Kent Ridge Road, Singapore 119076, Singapore}

\AtEndDocument{%
  \par\nobreak\bigskip
  \begingroup
  \footnotesize\hypersetup{hidelinks}%
  \indent\begin{tabular}{@{}l@{\quad}l@{}}
    \textit{Thai Duong Do:} &
      \href{mailto:dtduong@vnu.edu.vn}{\texttt{dtduong@vnu.edu.vn}},
      \href{mailto:dtduong@nus.edu.sg}{\texttt{dtduong@nus.edu.sg}}\\
    \noalign{\vskip 3pt}
    \textit{Hoang Hiep Pham:} &
      \href{mailto:phhiepvn@vnu.edu.vn}{\texttt{phhiepvn@vnu.edu.vn}}
  \end{tabular}\par
  \endgroup
}

\title{H\"older regularity for complex Monge--Amp\`ere equations with singularities}
\subjclass[2020]{32W20, 32U15}
\keywords{Complex Monge--Amp\`ere equation, H\"older continuity, Cegrell classes, pluripolar sets}
\date{December 27, 2026}
\begin{abstract}
We study solutions of complex Monge--Amp\`ere equations with a finite pole set $E$. When the measure outside $E$ admits a H\"older continuous subsolution, we give conditions near $E$ and near the boundary that imply local H\"older continuity on $\Omega\setminus E$, with explicit exponents. Under these hypotheses, if the measure is supported on $E$ and the boundary potential is $C^{0,\eta}$ near $\partial\Omega$, then the solution is locally $C^{0,\eta}$ on $\Omega\setminus E$, for $0<\eta\le 1$. We also prove that the Dirichlet problem has a unique solution for a class of prescribed singularities that includes isolated analytic singularities.
\end{abstract}
\maketitle

\tableofcontents

\section{Introduction and main results}

Let $\Omega\Subset\C^n$, $n\ge1$, be a bounded hyperconvex domain. We denote by $\PSH(\Omega)$ the plurisubharmonic (psh) functions on $\Omega$ and by $\PSH^-(\Omega)$ the nonpositive functions in $\PSH(\Omega)$. Let $dV$ denote Lebesgue measure on $\C^n$. We use the normalization
$$
 d^c=\frac{i}{2\pi}(\bar\partial-\partial),
 \qquad \ddc=\frac{i}{\pi}\partial\bar\partial,\qquad \omega_0=\ddc|z|^2.
$$

Cegrell introduced classes of negative psh functions on which the complex Monge--Amp\`ere operator is well defined \cite{Cegrell1998,Cegrell2004} (see Definition~\ref{def:cegrell}). For the domain of definition of this operator, see also \cite{Blocki2006}. For boundedness and boundary behavior in $\F(\Omega)$, see \cite{Pham2005,DoDo2020}, and for the Dirichlet problem and comparison principles in the Cegrell classes, see \cite{ACCP2009,NguyenPham2009,ACLR2025}.

For the Dirichlet problem with $L^p$ densities, $p>1$, see \cite{Kolodziej1996,Kolodziej1998}. On compact K\"ahler manifolds, Ko\l odziej studied H\"older continuity for such densities in \cite{Kolodziej2008}. For measures with H\"older continuous potentials, see \cite{DinhNguyen2014}, and for results on compact Hermitian manifolds, see \cite{KolodziejNguyen2018,KolodziejNguyen2019}. On domains in $\C^n$, Nguyen studied the H\"older continuous subsolution problem in \cite{Nguyen2018,Nguyen2020}, and Nguyen and Pham considered local subsolutions in \cite{NguyenPham2022}. For complex Hessian equations and continuity outside exceptional sets, see \cite{Nguyen2014} and \cite{DoDoPham2020}, respectively.

In this paper, motivated by the results on compact K\"ahler manifolds in \cite{Pham2010,DDGPKZ2014}, we study the local H\"older continuity of solutions with finitely many poles and possibly nonzero boundary values. Unless otherwise stated, we assume that $\Omega$ is strictly pseudoconvex with $C^\infty$ boundary. In Proposition~\ref{prop:hyperconvex}, we consider bounded hyperconvex domains under additional assumptions on the measure and the boundary behavior of $u$.

For $u\in\E(\Omega)$, we set
$$
 E=\{u=-\infty\},\qquad \mu_r=\1_{\Omega\setminus E}(\ddc u)^n.
$$
The measure $(\ddc u)^n$ may charge $E$. If $v$ is bounded and psh, it follows from Definition~3.1 and Theorem~6.9 of \cite{BedfordTaylor1982} that $(\ddc v)^n$ vanishes on pluripolar sets. We therefore require a H\"older continuous subsolution only for $\mu_r$.

We write $d_\partial(z)=\dist(z,\partial\Omega)$. For $r>0$, we set
$$
 V_r=\{z\in\Omega:d_\partial(z)<r\},\qquad
 \Omega_r=\{z\in\Omega:d_\partial(z)>r\}.
$$
We say that $H$ is $C^{0,\eta}$ near $\partial\Omega$ if $H|_{V_r}$ extends to a function in $C^{0,\eta}(\overline{V_r})$ for some $r>0$.

Fix a nonnegative radial function $\Psi\in C_c^\infty(B(0,1))$ of integral one. For a locally integrable function $f$ and a ball $\overline{B(z,t)}$ in its domain, we write
$$
 \rho_t f(z)=\int_{B(0,1)} f(z+t\xi)\Psi(\xi)\,dV(\xi),\qquad \rho_0 f=f .
$$
We use the same notation for radial averages on balls in $\mathbb R^d$, with $\Psi$ normalized in dimension $d$. For $0<\alpha\le1$, we set
\begin{equation}\label{eq:explicitkappa}
 \kappa_n(\alpha)=\frac{\alpha}{n(2-\alpha)+\alpha}.
\end{equation}

If $u\in\PSH^-(\Omega)$ is locally bounded outside a finite subset of $\Omega$, it follows from \cite[Theorems~1.1, 1.2 and~2.4]{Blocki2006} that $u\in\E(\Omega)$. In particular, $(\ddc u)^n$ is well defined under condition \textup{(i)} below.

\Needspace{6\baselineskip}
Our first main result gives a criterion for local H\"older continuity on $\Omega\setminus E$.

\begin{theorem}\label{thm:criterion}
Let $\Omega\Subset\C^n$ be a bounded strictly pseudoconvex domain with
$C^\infty$ boundary. Let $H\in\PSH^-(\Omega)$ be
$C^{0,\eta}$ near $\partial\Omega$, where $0<\eta\le1$.
Let $u\in\PSH^-(\Omega)$ with $E=\{u=-\infty\}=\{a_1,\ldots,a_N\}$, where $N\ge1$ and the points $a_j$ are distinct. Assume that:
\begin{enumerate}[label=\textup{(\roman*)},leftmargin=*]
\item $u$ is locally bounded on $\Omega\setminus E$;
\item the measure $\mu_r$ satisfies
$$
 \mu_r\le(\ddc v)^n,\qquad
 v\in\F(\Omega)\cap C^{0,\alpha}(\bar\Omega),\quad0<\alpha\le1;
$$
\item for each $j$, there exist a hyperconvex neighborhood $U_j\Subset\Omega$ of $a_j$ with $U_j\cap E=\{a_j\}$ and functions
$w_j\in\E(U_j)$, $h_j\in\Ea(U_j)$ such that $w_j(a_j)=-\infty$, $w_j$ is locally bounded on $U_j\setminus\{a_j\}$ and
\begin{align}
 u+h_j&\le w_j\quad\text{on }U_j,\label{eq:modelcomparison}\\
 (\ddc w_j)^n(\{a_j\})&=(\ddc u)^n(\{a_j\}).\label{eq:modelpolar}
\end{align}
For some integer $k\ge2$ and constants $C>0$, $0<r_0<1$, we have $B(a_j,2r_0)\Subset U_j$ and
\begin{equation}\label{eq:modelaverage}
 \rho_{|z-a_j|^k}w_j(z)+h_j(z)\le w_j(z)+C,
 \qquad 0<|z-a_j|<r_0,\quad 1\le j\le N;
\end{equation}
\item $u\le H$ near $\partial\Omega$ and
\begin{equation}\label{eq:boundary}
 \lim_{\Omega\ni z\to\xi}\bigl(H(z)-u(z)\bigr)=0,\qquad \xi\in\partial\Omega.
\end{equation}
\end{enumerate}
Then, for every exponent $\gamma$ satisfying
\begin{equation}\label{eq:criterionexplicit}
 0<\gamma\le\eta,\qquad
 \gamma<\frac{2\alpha\kappa_n(\alpha)}{(n+1)\alpha+1-\tfrac12(1+\kappa_n(\alpha))\eta}
\end{equation}
and every compact set $K\Subset\Omega\setminus E$, there is
$C_{K,\gamma}>0$ such that
$$
 |u(x)-u(y)|\le C_{K,\gamma}|x-y|^\gamma,\qquad x,y\in K.
$$
\end{theorem}

\begin{remark}\label{rem:criterionexponents}
Under the hypotheses of Theorem~\ref{thm:criterion}, let $0<\kappa\le1$ be any exponent for which $\mu_r$ satisfies inequality~\eqref{eq:extendfunctional} of Lemma~\ref{lem:functionalexplicit}. Take $\beta=\alpha$, or any $\beta>\alpha$ such that $0\le H-u\le C d_\partial^\beta$ near $\partial\Omega$. Then $u\in C^{0,\gamma}_{\loc}(\Omega\setminus E)$ for every $\gamma$ satisfying
$$
 0<\gamma\le\min\{\beta,\eta\},\qquad
 \gamma<\frac{2\beta\kappa}{(n+1)\beta+1-\tfrac12(1+\kappa)\eta}.
$$
If $H$ is pluriharmonic on a neighborhood of $\bar\Omega$, we may take
$$
 0<\gamma\le\beta,\qquad \gamma<\frac{2\kappa}{n+1}.
$$
\end{remark}

For a two-point condition equivalent to inequality~\eqref{eq:modelaverage}, see Remark~\ref{rem:pointwisemodel}. In Remark~\ref{rem:criterionlog}, we give a modulus of continuity at the limiting exponent in condition~\eqref{eq:criterionexplicit}. In dimension one, we obtain a stronger estimate. The moduli $r^\alpha$ for $0<\alpha<1$ and $r\log(e/r)$ for $\alpha=1$ are sharp (see Example~\ref{ex:mixedendpoint}).

\Needspace{6\baselineskip}
In \cite[Theorem~1.1]{Blocki2001}, B\l ocki proved $C^{1,1}$ regularity off weighted logarithmic poles for the Green function with zero boundary values. We next consider the case in which $(\ddc u)^n$ is supported on $E$.

\begin{theorem}\label{thm:purecriterion}
Under the hypotheses of Theorem~\ref{thm:criterion}, if $\mu_r=0$, then
$$
 u\in C^{0,\eta}_{\loc}(\Omega\setminus E).
$$
\end{theorem}

For $n\ge2$ and $0<\eta<1$, the exponent $\eta$ is sharp even for a single logarithmic pole (see Example~\ref{ex:pureeta} with $\chi=0$).

For Green functions with prescribed singularities and the degenerate Dirichlet problem, see \cite{Demailly1987,LelongRashkovskii1999,RashkovskiiSigurdsson2005,Rashkovskii2006,PhongSturm2010,PhongSturm2014}.

We write $u=w+O(1)$ if $w-C\le u\le w+C$ locally for some constant $C$, with both inequalities understood also at the poles. For the class $\F(\Omega,H)$, see Definition~\ref{def:boundaryclasses}.

\Needspace{6\baselineskip}
Our next theorem gives a necessary and sufficient condition for the existence of a solution with the prescribed singularities.

\begin{theorem}\label{thm:localmodels}
Let $H\in\PSH^-(\Omega)$ be maximal and $C^{0,\eta}$ near $\partial\Omega$, where $0<\eta\le1$.
Let $\mu_r$ be a nonnegative Borel measure satisfying
$\mu_r\le(\ddc v)^n$, where $v\in\F(\Omega)\cap C^{0,\alpha}(\bar\Omega)$ and $0<\alpha\le1$.
Let $E=\{a_1,\ldots,a_N\}\subset\Omega$ consist of $N\ge1$ distinct points.
For each $j$, let $U_j\Subset\Omega$ be a hyperconvex neighborhood of $a_j$ and let $w_j\in\E(U_j)$ be locally bounded on $U_j\setminus\{a_j\}$ with $w_j(a_j)=-\infty$.

There exists $u\in\F(\Omega,H)$ satisfying
\begin{equation}\label{eq:prescribed}
 (\ddc u)^n=\mu_r+\sum_{j=1}^N(\ddc w_j)^n(\{a_j\})\,\delta_{a_j},
 \qquad u(z)=w_j(z)+O(1)\quad(z\to a_j,\ 1\le j\le N)
\end{equation}
if and only if for each $j$ there exists a negative psh function $g_j$ in a neighborhood of $a_j$, locally bounded and maximal in the punctured neighborhood, such that
$$
 w_j(z)=g_j(z)+O(1)\qquad(z\to a_j).
$$
In this case the solution is unique.

Suppose that this solution exists and that inequality~\eqref{eq:modelaverage} holds for some $h_j\in\Ea(U_j)$, an integer $k\ge2$ and constants $C>0$, $0<r_0<1$ with $B(a_j,2r_0)\Subset U_j$ for every $j$. Then $u\in C^{0,\gamma}_{\loc}(\Omega\setminus E)$ for every $\gamma$ satisfying condition~\eqref{eq:criterionexplicit}.
\end{theorem}

The following corollary concerns measures supported on $E$.

\begin{corollary}\label{cor:purepoles}
Let $u$ be the solution in Theorem~\ref{thm:localmodels}. If $\mu_r=0$ and inequality~\eqref{eq:modelaverage} holds, then $u\in C^{0,\eta}_{\loc}(\Omega\setminus E)$.
\end{corollary}

For a counterexample to existence under inequality~\eqref{eq:modelaverage} alone, see Remark~\ref{rem:localestimates}. In Example~\ref{ex:irrationalweight}, we give a nonanalytic singularity and show that prescribing only the mass at the pole does not imply uniqueness, even when $\mu_r\ne0$.

For a holomorphic tuple $F=(f_1,\ldots,f_m)$, we denote its common zero set by $Z(F)$. At an isolated zero $a$ we set
$$
 m_a(F)=(\ddc\log\|F\|)^n(\{a\}).
$$
With our normalization, $(\ddc\log|z|)^n=\delta_0$.

\Needspace{6\baselineskip}
We now apply Theorem~\ref{thm:localmodels} to isolated analytic singularities.

\begin{theorem}\label{thm:analytic}
Let $H$, $\mu_r$, $v$, $\eta$ and $\alpha$ be as in Theorem~\ref{thm:localmodels}.
Let $E=\{a_1,\ldots,a_N\}\subset\Omega$, where the points are distinct and we allow $N=0$. For each $j$, let $\lambda_j>0$ and let $F_j$ be a holomorphic tuple whose only common zero in a neighborhood of $a_j$ is $a_j$. Then there is a unique $u\in\F(\Omega,H)$ satisfying
$$
 (\ddc u)^n=\mu_r+\sum_{j=1}^N\lambda_j^n m_{a_j}(F_j)\delta_{a_j},
 \qquad u(z)=\lambda_j\log\|F_j(z)\|+O(1)\quad(z\to a_j).
$$
Moreover, for every $\gamma$ satisfying condition~\eqref{eq:criterionexplicit}, we have
\begin{equation}\label{eq:analyticexponent}
 u\in C^{0,\gamma}_{\loc}(\Omega\setminus E).
\end{equation}
\end{theorem}

The exponents in Remark~\ref{rem:criterionexponents} with $\beta=\alpha$ also apply in Theorem~\ref{thm:localmodels} under condition~\eqref{eq:modelaverage} and in Theorem~\ref{thm:analytic} for all $N\ge0$.

\Needspace{10\baselineskip}
We next consider the full measure $(\lambda\ddc\log\|F\|)^n$. In Example~\ref{ex:densityorders}, its density off the zero set belongs to $L^p$ for $1<p<1+1/k$ and not for $p\ge1+1/k$, whereas every H\"older exponent $0<\gamma<2/3$ is admissible for all $k\ge1$.

\begin{corollary}\label{cor:direct}
Let $v\in\F(\Omega)\cap C^{0,\alpha}(\bar\Omega)$, $0<\alpha\le1$, and let $\lambda>0$. Let $F=(f_1,\ldots,f_m)$ be holomorphic near $\bar\Omega$. Assume that $E=Z(F)\cap\bar\Omega$ is finite and contained in $\Omega$. Then there is a unique $u\in\F(\Omega)$ satisfying
$$
 \begin{gathered}
 (\ddc u)^n=(\ddc v)^n+(\lambda\ddc\log\|F\|)^n,\\
 u(z)=\lambda\log\|F(z)\|+O(1)\quad(z\to a,\ a\in E).
 \end{gathered}
$$
Define the density $g\ge0$ by
$$
 g\,dV=\1_{\Omega\setminus E}
             (\lambda\ddc\log\|F\|)^n.
$$
Then $g\in L^p(\Omega)$ for some $p>1$, and
\begin{equation}\label{eq:directexponent}
 u\in C^{0,\gamma}_{\loc}(\Omega\setminus E),\qquad
 0<\gamma<\frac{2\kappa_n(\alpha)}{n+1}.
\end{equation}
If $(\ddc v)^n=f\,dV$ with $f\in L^\infty(\Omega)$, then conclusion~\eqref{eq:directexponent} holds for every $0<\gamma<2/(n+1)$.
\end{corollary}

\Needspace{6\baselineskip}
For $n\ge2$, the following corollary gives a modulus of continuity at each of the two limiting exponents in Corollary~\ref{cor:direct}.

\begin{corollary}\label{cor:directlog}
Under the hypotheses of Corollary~\ref{cor:direct}, let $n\ge2$ and set $\kappa=\kappa_n(\alpha)$. For every compact set $K\Subset\Omega\setminus E$ there exist $C_K>0$ and $0<r_K<1$ such that
\begin{equation}\label{eq:directlog}
 |u(x)-u(y)|\le C_K r^{2\kappa/(n+1)}[\log(e/r)]^{n/(n+1)},
 \qquad x,y\in K,\quad 0<r=|x-y|<r_K.
\end{equation}
If $(\ddc v)^n=f\,dV$ with $f\in L^\infty(\Omega)$, then inequality~\eqref{eq:directlog} also holds with $\kappa=1$.
\end{corollary}

For the stability estimate used in Corollaries~\ref{cor:direct} and~\ref{cor:directlog} and the optimality of its logarithmic exponent, see Proposition~\ref{prop:stabilitylog} and Example~\ref{ex:stabilitylogsharp}.

Our last theorem concerns the optimal exponent in the integral estimate used in the proof of Theorem~\ref{thm:criterion}. Let $\Ezero'(\Omega)$ be as in Definition~\ref{def:testclass}. For a finite nonnegative Borel measure $\mu$ on $\Omega$ and $s>0$, we set
$$
 \mathcal M_\mu(s)=\sup\left\{
 \int_\Omega|\varphi-\psi|\,d\mu:
 \ \varphi,\psi\in\Ezero'(\Omega),\
 \|\varphi-\psi\|_{L^1(dV)}\le s\right\}.
$$

\Needspace{7\baselineskip}
\begin{theorem}\label{thm:sharpfunctional}
Let $0<\alpha\le1$. If $v\in\F(\Omega)\cap C^{0,\alpha}(\bar\Omega)$ and $0\le\mu\le(\ddc v)^n$, then there exists $C>0$ such that
$$
 \mathcal M_\mu(s)\le C s^{\kappa_n(\alpha)},\qquad s>0.
$$
For every $n\ge1$ and $0<\alpha\le1$, there exist a function
$v\in\Ezero'(\mathbb B)\cap C^{0,\alpha}(\overline{\mathbb B})$ on the unit ball $\mathbb B\subset\C^n$ and constants $c,C,s_0>0$ such that, for $\mu=(\ddc v)^n$,
$$
 c s^{\kappa_n(\alpha)}\le\mathcal M_\mu(s)\le C s^{\kappa_n(\alpha)},\qquad 0<s<s_0.
$$
\end{theorem}

The paper is organized as follows. In Section~\ref{sec:prelim}, we prove Theorem~\ref{thm:sharpfunctional} and establish the stability and boundary estimates. In Section~\ref{sec:proofs}, we prove the local H\"older estimates and solve the Dirichlet problem with prescribed isolated singularities.

\Needspace{5\baselineskip}
\section{Preliminaries and integral estimates}\label{sec:prelim}

We omit $\Omega$ from the notation for function classes when the domain is clear. The constant $C$ may change from line to line.

\subsection{Cegrell classes, capacity and local models}\label{sec:cegrell}

For background on pluripotential theory, see \cite{Klimek1991,GuedjZeriahi2017}.

\Needspace{7\baselineskip}
We recall Cegrell's definitions (see \cite[p.~188]{Cegrell1998}, \cite[Definitions~4.1 and~4.6 and the remarks on p.~166]{Cegrell2004} and \cite[p.~132]{Cegrell2008}).

\begin{definition}\label{def:cegrell}
Let $\Omega\Subset\C^n$ be a bounded hyperconvex domain and let $u\in\PSH^-(\Omega)$.
\begin{enumerate}[label=\textup{(\roman*)},leftmargin=*]
\item $u\in\Ezero(\Omega)$ if $u$ is bounded,
$\int_\Omega(\ddc u)^n<\infty$ and $\lim_{z\to\xi}u(z)=0$ for every $\xi\in\partial\Omega$.
\item $u\in\F(\Omega)$ if there exist $u_j\in\Ezero(\Omega)$ such that
$$
 u_j\downarrow u\ \text{on }\Omega,\qquad \sup_j\int_\Omega(\ddc u_j)^n<\infty.
$$
\item $u\in\E(\Omega)$ if, for each open $D\Subset\Omega$, there is a $v\in\F(\Omega)$ with $v=u$ on $D$.
\item $u\in\Ea(\Omega)$ if $u\in\E(\Omega)$ and $(\ddc u)^n(P)=0$ for every pluripolar Borel set $P\subset\Omega$.
\end{enumerate}
\end{definition}

For $u\in\E(\Omega)$, we set $M(u)=\int_\Omega(\ddc u)^n$.
For monotonicity in $\E$ and $\F$, see \cite[Definition~4.4(1) and Theorem~4.5]{Cegrell2004} and \cite[Definition~2.3, pp.~615--616]{ACCP2009} with $H=0$. For the mass inequality, see \cite[Proposition~3.1(a)]{NguyenPham2009} with $k=n$, $r=1$ and $w_1=\cdots=w_n=0$.

\begin{proposition}\label{prop:massorder}
Let $u,\varphi\in\PSH^-(\Omega)$ with $u\le\varphi$. If $u\in\E(\Omega)$, then $\varphi\in\E(\Omega)$. If $u\in\F(\Omega)$, then $\varphi\in\F(\Omega)$ and $M(\varphi)\le M(u)$. If $u\in\Ezero(\Omega)$, then $\varphi\in\Ezero(\Omega)$.
\end{proposition}

For the mixed mass inequality and the closure of $\F(\Omega)$ under finite sums, see \cite[Corollary~5.6]{Cegrell2004} and \cite[p.~3338, \textup{(iv)}]{ACLR2025}, respectively.

\begin{corollary}\label{lem:mixedmass}
Let $\Omega\Subset\C^n$ be bounded and hyperconvex and let $u_1,\ldots,u_n\in\F(\Omega)$. Then
$$
 \int_\Omega\ddc u_1\wedge\cdots\wedge\ddc u_n
 \le\prod_{j=1}^n M(u_j)^{1/n}.
$$
Moreover, $\F(\Omega)$ is closed under finite sums.

If $\ddc\varphi\ge c\omega_0$ for some $\varphi\in\Ezero(\Omega)$ and $c>0$, then $(\Delta u)(\Omega)<\infty$ for every $u\in\F(\Omega)$.
\end{corollary}

Indeed, since $\varphi-c|z|^2$ is psh, it follows from positivity and the mixed mass inequality that
$$
 c^{n-1}\int_\Omega\ddc u\wedge\omega_0^{n-1}
 \le\int_\Omega\ddc u\wedge(\ddc\varphi)^{n-1}
 \le M(u)^{1/n}M(\varphi)^{(n-1)/n}.
$$
Here $\Delta u$ is a positive constant multiple of $\ddc u\wedge\omega_0^{n-1}$.

For $w\in\F(\Omega)$ and $0<M<\infty$ with $M(w)\le M$, we apply Theorem~B of \cite{ACKPZ2009} to $w/(2M^{1/n})$. Hence, we obtain
$$
 \int_\Omega e^{-w/M^{1/n}}\,dV\le C,\qquad
 \|w\|_{L^1(dV)}\le CM^{1/n},
$$
where $C$ depends only on $n$ and $\operatorname{diam}\Omega$. In particular, if $M(w)=0$, we let $M\downarrow0$ and obtain $w=0$.

\Needspace{7\baselineskip}
For the boundary values, see \cite[p.~133]{Cegrell2008} and \cite[Definitions~2.2 and~2.3]{ACCP2009}.

\begin{definition}\label{def:boundaryclasses}
We write $u\in\mathcal N(\Omega)$ if $u\in\E(\Omega)$ and its smallest maximal psh majorant is zero.
For maximal $H\in\E(\Omega)$, we set
\begin{align*}
 \F(\Omega,H)&=\{u\in\PSH(\Omega):H+v\le u\le H\text{ for some }v\in\F(\Omega)\},\\
 \mathcal N(\Omega,H)&=\{u\in\PSH(\Omega):H+v\le u\le H\text{ for some }v\in\mathcal N(\Omega)\}.
\end{align*}
\end{definition}

It follows from \cite[p.~133]{Cegrell2008} and Definition~\ref{def:boundaryclasses} that
$$
 \F(\Omega)\subset\mathcal N(\Omega),\qquad
 \F(\Omega,H)\subset\mathcal N(\Omega,H).
$$
If $v\in\F(\Omega)\cap C(\bar\Omega)$, it follows from \cite[p.~3338, \textup{(v)}]{ACLR2025} that
$$
 v(\xi)=\limsup_{\Omega\ni z\to\xi}v(z)=0,\qquad\xi\in\partial\Omega.
$$
In particular, $\F(\Omega)\cap C(\bar\Omega)=\Ezero(\Omega)\cap C(\bar\Omega)$.

For $u_1,\ldots,u_N\in\E(\Omega)$, their largest psh minorant is
$$
 w=\big(\sup\{f\in\PSH(\Omega):f\le u_j,\ 1\le j\le N\}\big)^*,
$$
where $f^*(z)=\limsup_{\xi\to z}f(\xi)$. Since $\sum_j u_j\in\E(\Omega)$ by \cite[p.~3338, \textup{(iv)}]{ACLR2025} and $\sum_j u_j\le w\le0$, it follows from Proposition~\ref{prop:massorder} that $w\in\E(\Omega)$. By successive applications of Corollary~2.9 of \cite{ACLR2025}, for every nonnegative measure $\nu$ we have
$$
 \1_{\{u_j>-\infty\}}(\ddc u_j)^n\le\nu\quad(1\le j\le N)
 \quad\Longrightarrow\quad
 \1_{\{w>-\infty\}}(\ddc w)^n\le\nu .
$$

\Needspace{10\baselineskip}
Let $H\in\E(\Omega)$ be maximal, $u\in\mathcal N(\Omega,H)$ and $v\in\E(\Omega)$ with $v\le H$. We will use the following comparison:
$$
 u\le v+C_K\quad\text{on each compact }K\Subset\Omega,\qquad
 (\ddc u)^n\le(\ddc v)^n
 \quad\Longrightarrow\quad v\le u .
$$
Indeed, we have $u\le\max\{u,v\}\le H$, so $\max\{u,v\}\in\mathcal N(\Omega,H)$. Since $v\le\max\{u,v\}\le v+C_K$ on $K$ for $C_K\ge0$, it follows from Lemma~3.2 and Theorem~2.2 of \cite{ACLR2025} that
\begin{align*}
 (\ddc\max\{u,v\})^n
 &=(\ddc v)^n &&\text{on }\{v=-\infty\},\\
 (\ddc\max\{u,v\})^n
 &\ge\1_{\{u\ge v\}}(\ddc u)^n+\1_{\{u<v\}}(\ddc v)^n
 &&\text{on }\{v>-\infty\}.
\end{align*}
Hence, $(\ddc\max\{u,v\})^n\ge(\ddc u)^n$. By applying Theorem~3.5(1) of \cite{ACLR2025} to $u$ and $\max\{u,v\}$, we obtain $u\ge\max\{u,v\}$, as desired.

\Needspace{6\baselineskip}
We recall the Bedford--Taylor capacity (see \cite[Definition~3.1]{BedfordTaylor1982}).

\begin{definition}\label{def:capacity}
For a Borel set $B\subset\Omega$, we set
$$
 \operatorname{Cap}(B,\Omega)
 =\sup\left\{\int_B(\ddc h)^n:h\in\PSH(\Omega),\ -1\le h\le0\right\}.
$$
\end{definition}

For a real partial derivative $D^\ell$ of order $\ell=1,2$, $t>0$ and a constant $c$, we have
$$
 D^\ell\rho_t f(x)=\frac{(-1)^\ell}{t^\ell}
 \int_{B(0,1)}\big(f(x+t\xi)-c\big)D^\ell\Psi(\xi)\,d\xi
$$
if $f$ is integrable on a neighborhood of $\overline{B(x,t)}\subset\mathbb R^d$. Indeed, we differentiate the convolution and use $\int D^\ell\Psi\,d\xi=0$.
In particular, if $B\subset\mathbb R^d$ is a ball of radius $R$ and $f\in L^1(2B)$, then
$$
 \|\nabla\rho_t f\|_{L^\infty(B)}
 \le t^{-d-1}\|\nabla\Psi\|_\infty\int_{2B}|f|\,dx,\qquad 0<t<R .
$$

\begin{remark}\label{rem:pointwisemodel}
Fix $j$. Inequality~\eqref{eq:modelaverage} for some integer $k\ge2$, $h_j\in\Ea(U_j)$, $C>0$ and $0<r_0<1$ with $B(a_j,2r_0)\Subset U_j$ is equivalent to the following condition. There exist $C>0$, $0<\sigma\le1$, $m\ge0$, $h\in\Ea(U_j)$ and $R>0$ with $B(a_j,2R)\Subset U_j$ such that
\begin{equation}\label{eq:pointwisemodel}
 |w_j(x)-w_j(y)|+h(x)+h(y)
 \le C\left(1+\frac{|x-y|^\sigma}{\min\{|x-a_j|,|y-a_j|\}^{m}}\right)
\end{equation}
for all $x,y\in B(a_j,R)\setminus\{a_j\}$.

Indeed, assume inequality~\eqref{eq:pointwisemodel}. Choose an integer $k\ge2$ with $k\sigma\ge m$ and take $0<2r_0<\min\{R,1\}$. For $0<|z-a_j|<r_0$ and $t=|z-a_j|^k$, we have
$$
 \tfrac12|z-a_j|\le |z+t\xi-a_j|\le\tfrac32|z-a_j|<R,\qquad|\xi|\le1.
$$
By applying inequality~\eqref{eq:pointwisemodel} with $x=z+t\xi$ and $y=z$, integrating against $\Psi(\xi)\,dV(\xi)$ and using $h\le\rho_t h$, we obtain
\begin{align*}
 \rho_t w_j(z)-w_j(z)+2h(z)
 &\le \rho_t w_j(z)-w_j(z)+\rho_t h(z)+h(z)\\
 &\le C\left(1+2^m |z-a_j|^{k\sigma-m}\right)\le C(1+2^m).
\end{align*}
Hence, inequality~\eqref{eq:modelaverage} holds with $2h$ in place of $h_j$. If $h_j$ satisfies inequality~\eqref{eq:modelcomparison}, then $h_j+2h\in\Ea(U_j)$ satisfies both inequalities, since $h_j+2h\le\min\{h_j,2h\}$.

Conversely, assume inequality~\eqref{eq:modelaverage}. For $x,y\in B(a_j,r_0)\setminus\{a_j\}$, set $t=\min\{|x-a_j|,|y-a_j|\}^k$. Since $t<r_0$, it follows from the gradient estimate above with $f=w_j$ that $\sup_{B(a_j,r_0)}|\nabla\rho_t w_j|\le Ct^{-2n-1}$.
For $z\in\{x,y\}$, it follows from the monotonicity of the radial means and condition~\eqref{eq:modelaverage} that
$$
 w_j(z)\le\rho_t w_j(z)\le\rho_{|z-a_j|^k}w_j(z)\le w_j(z)+C-h_j(z).
$$
Since $h_j\le0$, we obtain
\begin{align*}
 |w_j(x)-w_j(y)|+h_j(x)+h_j(y)
 &\le |\rho_t w_j(x)-\rho_t w_j(y)|+C\\
 &\le C t^{-2n-1}|x-y|+C.
\end{align*}
Hence, we obtain inequality~\eqref{eq:pointwisemodel} with $\sigma=1$, $m=(2n+1)k$ and $h=h_j$.

Suppose that $e^{w_j/\lambda}$ is Lipschitz with constant $L$ and $e^{w_j(z)/\lambda}\ge c|z-a_j|^k$ in a neighborhood of $a_j$, where $\lambda,c>0$ and $k\ge2$ is an integer. For $0<|z-a_j|$ sufficiently small, $t=|z-a_j|^k$ and $|\xi|\le1$, we have
$$
 e^{w_j(z+t\xi)/\lambda}\le e^{w_j(z)/\lambda}+Lt
 \le(1+L/c)e^{w_j(z)/\lambda}.
$$
By taking logarithms and averaging, we obtain $\rho_t w_j(z)\le w_j(z)+\lambda\log(1+L/c)$, which is inequality~\eqref{eq:modelaverage} with $h_j=0$.
\end{remark}

\subsection{The sharp integral estimate}

We use the normalized class of test functions from \cite[formula (2.3)]{Nguyen2018}.

\begin{definition}\label{def:testclass}
We set $\Ezero'=\Ezero'(\Omega)=\{\varphi\in\Ezero(\Omega):M(\varphi)\le1\}$.
\end{definition}

\Needspace{10\baselineskip}
Nguyen proved that $(\ddc v)^n$ is H\"older continuous on $\Ezero'$ for $v\in\Ezero\cap C^{0,\alpha}(\bar\Omega)$ (see \cite[Lemma~2.7]{Nguyen2018}). For $n=1$, the exponent $\alpha/2$ follows from the integral estimate for $m=1$ in \cite{CharabatiZeriahi2024}. We will prove the upper bound in Theorem~\ref{thm:sharpfunctional} for test functions in $\F(\Omega)$ with bounded Monge--Amp\`ere mass.

\begin{lemma}\label{lem:functionalexplicit}
Let $v\in\F(\Omega)\cap C^{0,\alpha}(\bar\Omega)$, where
$0<\alpha\le1$, and let $0\le\mu_r\le(\ddc v)^n$.
For $\kappa=\kappa_n(\alpha)$ and every $M>0$, we have
\begin{equation}\label{eq:measure}
 \int_\Omega|\varphi-\psi|\,d\mu_r
 \le C M^{(1-\kappa)/n}\|\varphi-\psi\|_{L^1(dV)}^\kappa
\end{equation}
for all $\varphi,\psi\in\F(\Omega)$ with $M(\varphi),M(\psi)\le M$.
The constant $C$ depends only on $\Omega$, $\alpha$, $\|v\|_{C^{0,\alpha}(\bar\Omega)}$ and $M(v)$.

Let $\Omega$ be a bounded hyperconvex domain and let $\mu_r$ be a nonnegative Borel measure on $\Omega$ which vanishes on pluripolar sets. If, for some $0<\kappa\le1$ and $C>0$,
\begin{equation}\label{eq:extendfunctional}
 \int_\Omega|\varphi-\psi|\,d\mu_r
 \le C\|\varphi-\psi\|_{L^1(dV)}^\kappa,\qquad \varphi,\psi\in\Ezero',
\end{equation}
then inequality~\eqref{eq:measure} holds for every $M>0$ with the same $C$ and $\kappa$.
\end{lemma}
\begin{proof}
We first prove inequality~\eqref{eq:extendfunctional} for $\mu_r\le(\ddc v)^n$ and $\kappa=\kappa_n(\alpha)$. By the equality following Definition~\ref{def:boundaryclasses}, $v\in\Ezero(\Omega)$. Let $K=[v]_{C^{0,\alpha}(\bar\Omega)}$. For $\delta>0$, choose $z_1,\ldots,z_N\in\bar\Omega$ such that $\bar\Omega\subset\bigcup_{j=1}^N B(z_j,\delta)$. We set
$$
 Q_j(z)=v(z_j)+K\delta^\alpha+K\delta^{\alpha-2}|z-z_j|^2,\qquad 1\le j\le N.
$$
Let $v_\delta$ be the largest psh minorant of $0,Q_1,\ldots,Q_N$. Since $d^\alpha\le\delta^\alpha+\delta^{\alpha-2}d^2$ for $d\ge0$, we have $v\le Q_j$ on $\Omega$ for every $j$. For $z\in B(z_j,\delta)\cap\Omega$, we obtain
$$
 0\le v_\delta(z)-v(z)\le Q_j(z)-v(z)\le 3K\delta^\alpha .
$$
Since $v\le v_\delta\le0$, it follows from Proposition~\ref{prop:massorder} that $v_\delta\in\Ezero$ and $M(v_\delta)\le M(v)$. Since $\ddc Q_j=K\delta^{\alpha-2}\omega_0$ for every $j$, it follows from the estimate for psh minorants in Section~\ref{sec:cegrell}, applied after subtracting a common constant to make all functions negative, that
$$
 (\ddc v_\delta)^n\le K^n\delta^{-n(2-\alpha)}\omega_0^n.
$$

For $\varphi\in\Ezero'$, it follows from integration by parts in $\Ezero$ (see the remark after Definition~4.6 in \cite{Cegrell2004}) and Corollary~\ref{lem:mixedmass} that
\begin{align*}
 0&\le\int_\Omega(-\varphi)\big((\ddc v)^n-(\ddc v_\delta)^n\big)\\
 &=\sum_{j=0}^{n-1}\int_\Omega(v_\delta-v)\,\ddc\varphi
        \wedge(\ddc v)^j\wedge(\ddc v_\delta)^{n-1-j}\\
 &\le 3nK\delta^\alpha(1+M(v))^{(n-1)/n}.
\end{align*}
By applying this estimate to $\varphi,\psi\in\Ezero'$ and using $\omega_0^n=(2^n n!/\pi^n)\,dV$, we obtain
\begin{align*}
 \left|\int_\Omega(\varphi-\psi)(\ddc v)^n\right|
 &\le\int_\Omega|\varphi-\psi|(\ddc v_\delta)^n+C\delta^\alpha\\
 &\le C'\left(\delta^{-n(2-\alpha)}\|\varphi-\psi\|_{L^1(dV)}+\delta^\alpha\right).
\end{align*}
If $\|\varphi-\psi\|_{L^1(dV)}>0$, we take $\delta^{n(2-\alpha)+\alpha}=\|\varphi-\psi\|_{L^1(dV)}$. Then
$$
 \delta^{-n(2-\alpha)}\|\varphi-\psi\|_{L^1(dV)}
 =\delta^\alpha=\|\varphi-\psi\|_{L^1(dV)}^\kappa.
$$
Otherwise, we let $\delta\downarrow0$. By applying Lemma~2.2 of \cite{Nguyen2018} to $(\ddc v)^n$, we obtain
$$
 \int_\Omega|\varphi-\psi|\,d\mu_r
 \le\int_\Omega|\varphi-\psi|(\ddc v)^n
 \le C\|\varphi-\psi\|_{L^1(dV)}^\kappa.
$$

Assume now that inequality~\eqref{eq:extendfunctional} holds on a bounded hyperconvex domain. Let $\varphi,\psi\in\F(\Omega)$ with $M(\varphi),M(\psi)\le M$. By Definition~\ref{def:cegrell}\textup{(ii)} and Proposition~\ref{prop:massorder}, we may choose $\varphi_j,\psi_j\in\Ezero$ such that
$$
 \varphi_j\downarrow\varphi,\qquad \psi_j\downarrow\psi,\qquad
 M^{-1/n}\varphi_j,\ M^{-1/n}\psi_j\in\Ezero'.
$$
Since $|\varphi_j-\psi_j|\le|\varphi|+|\psi|\in L^1(\Omega)$, we have $\varphi_j-\psi_j\to\varphi-\psi$ in $L^1(dV)$. The convergence also holds $\mu_r$-almost everywhere since $\mu_r$ vanishes on pluripolar sets. It thus follows from Fatou's lemma and inequality~\eqref{eq:extendfunctional} that
\begin{align*}
 \int_\Omega|\varphi-\psi|\,d\mu_r
 &\le\liminf_{j\to\infty}\int_\Omega|\varphi_j-\psi_j|\,d\mu_r\\
 &\le CM^{(1-\kappa)/n}\lim_{j\to\infty}\|\varphi_j-\psi_j\|_{L^1(dV)}^\kappa\\
 &=CM^{(1-\kappa)/n}\|\varphi-\psi\|_{L^1(dV)}^\kappa,
\end{align*}
as desired.
\end{proof}

\Needspace{6\baselineskip}
For the lower bound in Theorem~\ref{thm:sharpfunctional}, we will use one measure $\mu$ for all sufficiently small $s>0$.

\begin{example}\label{ex:functionalsharpness}
Let $\mathbb B$ be the unit ball in $\C^n$ and $0<\alpha\le1$.

\smallskip\noindent
\emph{Step 1.} We will choose a compact set $K\subset\{|x|\le a\}\subset\C$, where $a=1/(8\sqrt n)$, and a probability measure $\sigma$ on $K$ such that
$$
 c r^\alpha\le \sigma(B(x,r))\le C r^\alpha,\qquad x\in K,\quad 0<r<a.
$$
For $0<\alpha<1$, we set $q=2^{-1/\alpha}$ and take the Cantor set $K\subset[0,a]$ defined by
$$
 K=qK\cup\big(a(1-q)+qK\big),\qquad
 \sigma=\frac{\mathcal H^\alpha|_K}{\mathcal H^\alpha(K)},
$$
where $\mathcal H^\alpha$ denotes $\alpha$-dimensional Hausdorff measure. Since $q<1/2$, the intervals $(0,qa)$ and $(a(1-q),a)$ are disjoint, so the open set condition holds on $(0,a)$. Since $2q^\alpha=1$, it follows from \cite[Theorem~5.3(1) and part~(b) of its proof]{Hutchinson1981} that $0<\mathcal H^\alpha(K)<\infty$ and that $\sigma$ satisfies the stated inequalities. For $\alpha=1$, we take normalized arclength on $K=\{|x|=a\}$. Then $\sigma(B(x,r))=(2/\pi)\arcsin(r/(2a))$ for $x\in K$ and $0<r<a$.

We set $K_r=\{x\in\C:\dist(x,K)<r\}$. If $x\in K_r$, choose $y\in K$ with $|x-y|<r$. Then
$$
 B(x,r)\subset B(y,2r),\qquad B(y,r)\subset B(x,2r).
$$
Hence, $\sigma(B(x,r))\le C r^\alpha$ for all $x\in\C$ and $r>0$. By Tonelli's theorem, for $0<r<a$ we have
$$
 c r^\alpha\operatorname{Area}(K_r)
 \le\int_\C\sigma(B(x,2r))\,dV(x)=4\pi r^2.
$$

\smallskip\noindent
\emph{Step 2.} We will estimate the logarithmic potential of $\sigma$ and its circular means. For $x\in\C$ and $0\le r<a$, we set
$$
 w_r(x)=\int_K\log\frac{\max\{r,|x-y|\}}{2}\,d\sigma(y).
$$
For $r>0$, $w_r$ is continuous and subharmonic on $\C$. By Tonelli's theorem and Step~1, we have
$$
 c r^\alpha\1_K(x)\le w_r(x)-w_0(x)
 =\int_0^r\sigma(B(x,t))\,\frac{dt}{t}
 \le C r^\alpha\1_{K_r}(x).
$$
Thus $w_r\downarrow w_0$ uniformly as $r\downarrow0$. Hence $w_0$ is continuous and subharmonic, with $\ddc w_0=\sigma$.

Let $\mathbb D$ be the unit disc. For $0<\alpha<1$, it follows from the circle mean formula that
$$
 w_r(x)=\frac1{2\pi}\int_0^{2\pi}w_0(x+re^{i\theta})\,d\theta,\qquad
 0\le\rho_r w_0(x)-w_0(x)\le w_r(x)-w_0(x)\le Cr^\alpha .
$$
By applying Lemma~\ref{lem:localaverageholder} below on $B(0,2)$ with exponent $\alpha$ and $\lambda=0$, we obtain $w_0\in C^{0,\alpha}(\overline{\mathbb D})$. For $\alpha=1$, by the same circle mean formula, we have
$$
 w_0(x)=\log\frac{\max\{a,|x|\}}{2},\qquad
 |w_0(x)-w_0(y)|\le a^{-1}|x-y|.
$$

\smallskip\noindent
\emph{Step 3.} We will construct $\varphi_r,\psi_r\in\Ezero'(\mathbb B)$ with $\varphi_r=\psi_r$ outside $K_r^n$. We set $\rho(z)=(|z|^2-1)/2$. Then
$$
 M(\rho)=2^{-n}\int_{\mathbb B}\omega_0^n=1.
$$
Since $w_0$ is bounded on $\mathbb D$, choose $c_0>0$ so small that
$$
 \rho(z)\le-3/8<c_0\sum_{j=1}^n w_0(z_j),\qquad |z|<1/2.
$$
For $0\le r<a$, we set
\begin{align*}
 \varphi_r(z)&=\max\left\{\rho(z),c_0\sum_{j=1}^n w_r(z_j)\right\},\qquad v=\varphi_0,\\
 \psi_r(z)&=\max\left\{\rho(z),c_0\max_{1\le j\le n}
 \left(w_0(z_j)+\sum_{k\ne j}w_r(z_k)\right)\right\}.
\end{align*}
Since $w_r\le\log((1+a)/2)<0$ on $\mathbb D$, we have
$$
 \rho\le v\le\psi_r\le\varphi_r\le0.
$$
It follows from Proposition~\ref{prop:massorder} that $v,\varphi_r,\psi_r\in\Ezero'(\mathbb B)$. By Step~2, we have $v\in C^{0,\alpha}(\overline{\mathbb B})$.

On $B(0,1/2)$, we have $v(z)=c_0\sum_{j=1}^n w_0(z_j)$. Since $\ddc w_0=\sigma$, by applying Theorem~2.1 and Corollary~2.2 of \cite{BedfordTaylor1982} to smooth decreasing approximations of $w_0$ in each variable, we obtain
$$
 \mu:=(\ddc v)^n=c_0^n n!\bigwedge_{j=1}^n\ddc w_0(z_j)
 =c_0^n n!\,\sigma^{\otimes n}\quad\text{on }B(0,1/2).
$$
In particular, $\mu(K^n)=c_0^n n!$.

For $0<r<a$, we have $K_r^n\subset B(0,1/2)$. On $K_r^n$, the sums defining $\varphi_r$ and $\psi_r$ exceed $\rho$. Outside $K_r^n$, we have $w_r(z_j)=w_0(z_j)$ for some $j$. Hence, on $\mathbb B$,
$$
 \varphi_r(z)-\psi_r(z)=c_0\min_{1\le j\le n}\{w_r(z_j)-w_0(z_j)\}.
$$
It thus follows from Step~2 that
$$
 c r^\alpha\1_{K^n}\le\varphi_r-\psi_r\le C r^\alpha\1_{K_r^n}.
$$
\end{example}

\begin{proof}[Proof of Theorem~\ref{thm:sharpfunctional}]
By Lemma~\ref{lem:functionalexplicit}, we have $\mathcal M_\mu(s)\le C s^{\kappa_n(\alpha)}$ for every $s>0$. By integrating the last inequalities in Example~\ref{ex:functionalsharpness} and using $\operatorname{Area}(K_r)\le C r^{2-\alpha}$ and $\mu(K^n)>0$, we obtain
$$
 \|\varphi_r-\psi_r\|_{L^1(dV)}\le C r^{n(2-\alpha)+\alpha},
 \qquad\int_{\mathbb B}|\varphi_r-\psi_r|\,d\mu\ge c r^\alpha.
$$
For $s>0$ sufficiently small, take $r=(s/C)^{1/[n(2-\alpha)+\alpha]}$. Then
$$
 \mathcal M_\mu(s)\ge c r^\alpha=c(s/C)^{\kappa_n(\alpha)},
$$
as desired.
\end{proof}

\subsection{Capacity and stability estimates}

\Needspace{11\baselineskip}
For the capacity estimate on compact sets in smoothly bounded strictly pseudoconvex domains, see \cite[Proposition~2.9, inequality~(2.22)]{Nguyen2018}.

\begin{corollary}\label{cor:capdomination}
Let $\Omega\Subset\C^n$ be a bounded hyperconvex domain. Suppose that $\mu_r$ is a finite nonnegative Borel measure which vanishes on pluripolar sets and satisfies inequality~\eqref{eq:extendfunctional} for some $0<\kappa\le1$. Then there exist $A,c>0$ such that for every Borel set $B\subset\Omega$ of finite capacity,
\begin{equation}\label{eq:stabilityexpcap}
 \mu_r(B)\le A\exp\!\bigl(-c\operatorname{Cap}(B,\Omega)^{-1/n}\bigr),
\end{equation}
where the right-hand side is zero if $\operatorname{Cap}(B,\Omega)=0$. Moreover, for each $\tau>0$ there exists $A_\tau>0$ such that
\begin{equation}\label{eq:allcapacitypowers}
 \mu_r(B)\le A_\tau\operatorname{Cap}(B,\Omega)^{1+\tau}
 \qquad\text{for every Borel set }B\subset\Omega .
\end{equation}

If $\Omega$ is smoothly bounded and strictly pseudoconvex, the same estimates hold for every Borel measure $\mu_r$ satisfying
$$
 0\le\mu_r\le(\ddc v)^n+g\,dV,\qquad
 v\in\F(\Omega)\cap C^{0,\alpha}(\bar\Omega),\quad
 0\le g\in L^p(\Omega),
$$
where $0<\alpha\le1$ and $1<p<\infty$. In this case the constants are uniform for fixed $v$, $p$ and $\|g\|_{L^p(\Omega)}$.
\end{corollary}
\begin{proof}
Let $K\Subset\Omega$ be compact. Nguyen's proof applies to bounded hyperconvex domains. Indeed, the exponential integral estimate after Corollary~\ref{lem:mixedmass} holds with $M=1$, and for the relative extremal function $h_K^*$ we have
$$
 h_K^*\in\Ezero,\qquad M(h_K^*)=\operatorname{Cap}(K,\Omega),\qquad
 h_K^*=-1\quad\mu_r\text{-a.e. on }K
$$
by \cite[Section~2]{ACKPZ2009}, \cite[Theorem~7.1]{BedfordTaylor1982} and the fact that $\mu_r$ vanishes on pluripolar sets.
For a Borel set $B\subset\Omega$ of finite capacity, it follows from inner regularity and the monotonicity of capacity that
$$
 \mu_r(B)=\sup_{\substack{K\subset B\\K\ \mathrm{compact}}}\mu_r(K)
 \le A\exp\!\bigl(-c\operatorname{Cap}(B,\Omega)^{-1/n}\bigr).
$$
For inequality~\eqref{eq:allcapacitypowers}, we take
$$
 A_\tau=A\sup_{t>0}t^{-1-\tau}\exp(-ct^{-1/n})<\infty .
$$

Suppose now that $\Omega$ is smoothly bounded and strictly pseudoconvex. By Lemma~\ref{lem:functionalexplicit}, we may apply the first part to $(\ddc v)^n$. For $dV$, inequality~\eqref{eq:extendfunctional} holds with $\kappa=1$. It thus follows from H\"older's inequality that
\begin{align*}
 \mu_r(B)&\le\int_B(\ddc v)^n+\|g\|_{L^p(\Omega)}\operatorname{Vol}(B)^{1-1/p}\\
 &\le A'\exp\!\big(-c'\operatorname{Cap}(B,\Omega)^{-1/n}\big),
\end{align*}
as desired.
\end{proof}

We will prove a stability estimate for $u$ and $\varphi$ when their Monge--Amp\`ere measures agree on the common pole set.

\begin{lemma}\label{lem:stability}
Let $\Omega\Subset\C^n$ be a bounded hyperconvex domain. Let $u,\varphi\in\E(\Omega)$ satisfy $u\le\varphi\le0$ on $\Omega$ and $u=\varphi$ near $\partial\Omega$. Suppose that $E=\{u=-\infty\}=\{\varphi=-\infty\}$ is compact in $\Omega$, that $u$ is locally bounded on $\Omega\setminus E$ and that
$$
 \1_E(\ddc u)^n=\1_E(\ddc\varphi)^n.
$$
If $\mu_r=\1_{\Omega\setminus E}(\ddc u)^n$ satisfies inequality~\eqref{eq:allcapacitypowers} for some $\tau>0$ and $A_\tau>0$, then
\begin{equation}\label{eq:stability}
 \varphi\le u+C\left(\int_{\Omega\setminus E}(\varphi-u)\,d\mu_r\right)^{\frac{\tau}{n+(n+1)\tau}},
 \qquad C=C(n,\tau,A_\tau).
\end{equation}
\end{lemma}
\begin{proof}
For $s>0$, we set
$$
 D_s=\{u+s<\varphi\},\qquad I=\int_{\Omega\setminus E}(\varphi-u)\,d\mu_r .
$$
Let $t>0$ and $h\in\PSH(\Omega)$ with $-1\le h\le0$. Since $th-s$ is bounded and psh, it follows from \cite[p.~3338, \textup{(iv)}]{ACLR2025} and Proposition~\ref{prop:massorder} that
$$
 \varphi-s+th\in\E(\Omega),\qquad
 \psi:=\max\{u,\varphi-s+th\}\in\E(\Omega).
$$
Since $\varphi-s-t\le\psi\le\varphi$, it follows from Lemma~3.2 of \cite{ACLR2025} and the hypothesis on $E$ that
$$
 \1_E(\ddc\psi)^n=\1_E(\ddc\varphi)^n=\1_E(\ddc u)^n .
$$
Since $u=\varphi$ near $\partial\Omega$, we may choose an open set $D\Subset\Omega$ with $E\cup\overline{\{u<\varphi\}}\subset D$. We have $u\le\psi$ and $u=\psi$ outside a compact subset of $D$. By applying the estimate on $W$ in the proof of Proposition~3.1(b) of \cite[p.~5544]{NguyenPham2009} with $W=D$, $k=n$, $r=1$ and $w_1=\cdots=w_n=0$, we obtain
$$
 \int_{D\setminus E}(\ddc\psi)^n
 =\int_D(\ddc\psi)^n-\int_E(\ddc u)^n
 \le\int_D(\ddc u)^n-\int_E(\ddc u)^n=\mu_r(D)<\infty .
$$
Since $D_{s+t}\subset\{u<\varphi-s+th\}\subset D_s$ and $(\ddc(\varphi-s+th))^n\ge t^n(\ddc h)^n$, it follows from Theorem~2.2 of \cite{ACLR2025} that
$$
 \mu_r(D\setminus D_s)+t^n\int_{D_{s+t}}(\ddc h)^n
 \le\int_{D\setminus E}(\ddc\psi)^n\le\mu_r(D).
$$
By taking the supremum over $h$ as in Definition~\ref{def:capacity} and using $(s/2)\mu_r(D_{s/2})\le I$, we obtain
\begin{equation}\label{eq:cap}
 \begin{aligned}
 t^n\operatorname{Cap}(D_{s+t},\Omega)&\le\mu_r(D_s),\\
 \operatorname{Cap}(D_s,\Omega)&\le\frac{2^n}{s^n}\mu_r(D_{s/2})
 \le\frac{2^{n+1}I}{s^{n+1}} .
 \end{aligned}
\end{equation}

It thus follows from inequalities~\eqref{eq:allcapacitypowers} and~\eqref{eq:cap} that
$$
 \operatorname{Cap}(D_{s+t},\Omega)
 \le A_\tau t^{-n}\operatorname{Cap}(D_s,\Omega)^{1+\tau}.
$$
Since $D_{s+t}\subset D_s\Subset\Omega$, $\operatorname{Cap}(D_s,\Omega)$ is finite and nonincreasing in $s$. If $\operatorname{Cap}(D_t,\Omega)=0$, then $\varphi\le u+t$ almost everywhere and hence everywhere.
By applying Stampacchia's lemma with exponents $n$ and $1+\tau$ (see \cite[formulas~(4.2)--(4.3)]{Stampacchia1965} and \cite[Lemma~1.1(i)]{GaoZhangMa2026}), we obtain
\begin{equation}\label{eq:stabilitylevel}
 \sup_{\Omega\setminus E}(\varphi-u)
 \le s+2^{1+1/\tau}A_\tau^{1/n}\operatorname{Cap}(D_s,\Omega)^{\tau/n},
 \qquad s>0.
\end{equation}

By inequality~\eqref{eq:stabilitylevel} with $s=1$, we have $I\le\mu_r(\{u<\varphi\})\sup_{\Omega\setminus E}(\varphi-u)<\infty$. It thus follows from inequalities~\eqref{eq:cap} and~\eqref{eq:stabilitylevel} that
$$
 \sup_{\Omega\setminus E}(\varphi-u)
 \le s+C\big(I/s^{n+1}\big)^{\tau/n},\qquad s>0.
$$
If $I=0$, we let $s\downarrow0$. Otherwise, we take $s=I^{\tau/[n+(n+1)\tau]}$, so $(I/s^{n+1})^{\tau/n}=s$. Hence, we obtain inequality~\eqref{eq:stability}, as desired.
\end{proof}

\Needspace{12\baselineskip}
For stability estimates for bounded solutions of complex Hessian equations, see \cite{CharabatiZeriahi2024}. Under exponential domination by capacity, we obtain the following estimate at the limiting exponent $1/(n+1)$.

\begin{proposition}\label{prop:stabilitylog}
Assume the hypotheses of Lemma~\ref{lem:stability} with inequality~\eqref{eq:allcapacitypowers} replaced by inequality~\eqref{eq:stabilityexpcap} for some $A,c>0$. If $0<I\le1$ and
$$
 \int_{\Omega\setminus E}(\varphi-u)\,d\mu_r\le I,
$$
then
\begin{equation}\label{eq:stabilitylog}
 \sup_{\Omega\setminus E}(\varphi-u)
 \le C I^{1/(n+1)}[\log(e/I)]^{n/(n+1)},\qquad C=C(n,A,c).
\end{equation}
\end{proposition}
\begin{proof}
Let $D_s$ be as in the proof of Lemma~\ref{lem:stability}. We take
$$
 s=2 I^{1/(n+1)}\left[\left(1+\frac{2n}{c}\right)\log(e/I)\right]^{n/(n+1)}.
$$
Since $s\ge I$, it follows from inequalities~\eqref{eq:cap} and~\eqref{eq:stabilityexpcap} that
\begin{align*}
 \operatorname{Cap}(D_s,\Omega)
 &\le \frac{2^{n+1}I}{s^{n+1}}
 \le\left(\frac{c}{2n\log(e/I)}\right)^n,\\
 s^n\operatorname{Cap}(D_{2s},\Omega)
 &\le\mu_r(D_s)\le A\exp\!\bigl(-2n\log(e/I)\bigr)
 \le A s^{2n}.
\end{align*}
By applying inequality~\eqref{eq:stabilitylevel} at $2s$ with $\tau=1$ and $A_1$ as in the proof of Corollary~\ref{cor:capdomination}, we obtain
\begin{equation*}
 \sup_{\Omega\setminus E}(\varphi-u)
 \le 2s+4A_1^{1/n}\operatorname{Cap}(D_{2s},\Omega)^{1/n}
 \le C s,\qquad C=C(n,A,c).\qedhere
\end{equation*}
\end{proof}

For the power $I^{1/(n+1)}$ in inequality~\eqref{eq:stabilitylog}, we will show that no logarithmic exponent smaller than $n/(n+1)$ works uniformly for $(\ddc u)^n\le\omega_0^n$.

\begin{example}\label{ex:stabilitylogsharp}
On the unit ball $\mathbb B\subset\C^n$, let $0<r<e^{-1}$ and set
$$
 u_r(z)=
 \begin{cases}
 |z|^2-r+r\log r,& |z|^2\le r,\\
 r\log|z|^2,& r<|z|^2<1,
 \end{cases}
 \qquad
 \varphi_r=\max\{u_r,-r\}.
$$
Since $r\partial\log|z|^2=\partial|z|^2$ on $\{|z|^2=r\}$, we have $u_r\in C^1(\mathbb B)$ and, as currents,
$$
 0\le\ddc u_r
 =\1_{\{|z|^2<r\}}\omega_0+
 r\1_{\{|z|^2>r\}}\ddc\log|z|^2\le\omega_0.
$$
By positivity of mixed products, $(\ddc u_r)^n\le\omega_0^n$. Since $\omega_0^n(\{|z|^2=r\})=0$ and $(\ddc\log|z|^2)^n=0$ for $z\ne0$, we obtain
$$
 (\ddc u_r)^n=\1_{\{|z|^2<r\}}\omega_0^n,\qquad
 \varphi_r=u_r\quad(e^{-1}\le |z|^2<1).
$$
Since $u_r\in\Ezero(\mathbb B)$ and $u_r\le\varphi_r\le0$, it follows from Proposition~\ref{prop:massorder} that $\varphi_r\in\Ezero(\mathbb B)$. By applying Corollary~\ref{cor:capdomination} with $v(z)=|z|^2-1$ and $g=0$, we obtain inequality~\eqref{eq:stabilityexpcap} for $(\ddc u_r)^n$ with $A,c$ independent of $r$.

On $\{|z|^2\le r\}$, we have $\varphi_r-u_r=r\log(1/r)-|z|^2$. Since $\omega_0^n=(2^n n!/\pi^n)\,dV$, by setting $t=|z|^2$ we obtain
\begin{align*}
 \sup_{\mathbb B}(\varphi_r-u_r)
 &=\varphi_r(0)-u_r(0)=r\log(1/r),\\
 I_r:=\int_{\mathbb B}(\varphi_r-u_r)(\ddc u_r)^n
 &=2^n n\int_0^r\bigl(r\log(1/r)-t\bigr)t^{n-1}\,dt\\
 &=2^n r^{n+1}\left(\log(1/r)-\frac{n}{n+1}\right).
\end{align*}
Since $I_r\to0$ and $\log(e/I_r)/\log(1/r)\to n+1$, we obtain
$$
 \lim_{r\downarrow0}
 \frac{\sup_{\mathbb B}(\varphi_r-u_r)}
 {I_r^{1/(n+1)}[\log(e/I_r)]^{n/(n+1)}}
 =[2(n+1)]^{-n/(n+1)}>0.
$$
\end{example}

\subsection{Laplacian estimates and H\"older continuity}

For related estimates for bounded functions, see \cite[Lemma~4.3 and Theorem~4.9]{Nguyen2020}. We will estimate $(\Delta u)(\Omega_\varepsilon)$ and $\int_{\{u>-\infty\}}(\varphi-u)\,d\mu_r$ for functions that may have poles in $\Omega$.

\begin{lemma}\label{lem:collarlocalization}
Let $\Omega$ be smoothly bounded and strictly pseudoconvex, $u\in\PSH^-(\Omega)$ and $0\le\eta\le1$. If $\eta=0$, assume that $u$ is bounded near $\partial\Omega$. If $\eta>0$, assume that
$$
 H+v_0\le u\le H\quad\text{near }\partial\Omega
$$
for some $v_0\in\Ezero(\Omega)$ and some real-valued function $H$ of class $C^{0,\eta}$ near $\partial\Omega$. Then, for all sufficiently small $\varepsilon>0$,
\begin{equation}\label{eq:collartrace}
 (\Delta u)(\Omega_\varepsilon)\le C\varepsilon^{\eta-1}.
\end{equation}

Let $\mu_r$ be a nonnegative Borel measure that vanishes on pluripolar sets and satisfies inequality~\eqref{eq:extendfunctional} with exponent $0<\kappa\le1$. If $\varphi\in\PSH^-(\Omega)$, $u\le\varphi$ on $\Omega$ and $\varphi=u$ on $\Omega\setminus\Omega_{2\varepsilon}$, then
\begin{equation}\label{eq:collarfunctional}
 \int_{\{u>-\infty\}}(\varphi-u)\,d\mu_r
 \le C\varepsilon^{-(1-\eta/2)(1-\kappa)}
                  \|\varphi-u\|_{L^1(dV)}^\kappa .
\end{equation}
The constants are independent of $\varepsilon$ and $\varphi$.
If $\eta>0$ and we replace $H+v_0\le u\le H$ by $|u-H|\le C d_\partial^\beta$ near $\partial\Omega$ for some $\beta>0$, then inequality~\eqref{eq:collartrace} holds with $\min\{\eta,\beta\}$ in place of $\eta$.
\end{lemma}
\begin{proof}
Choose a smooth defining function $\rho<0$ such that $\ddc\rho\ge\omega_0$ on $\Omega$ and $d_\partial\le-\rho\le C d_\partial$ near $\partial\Omega$. For $\eta=0$, we set $H=v_0=0$.

For $\eta>0$, choose $r>0$ such that $H\in C^{0,\eta}(\overline{V_r})$ and extend $H|_{\overline{V_r}}$ to $\C^n$ by
$$
 H(z)=\inf_{\xi\in\overline{V_r}}\big\{H(\xi)+[H]_{C^{0,\eta}(\overline{V_r})}|z-\xi|^\eta\big\}.
$$
By the H\"older continuity of $H$ and the differentiation formula in Section~\ref{sec:cegrell} with $c=H(z)$, for $0<t<1$ and $\ell=1,2$ we obtain
\begin{align*}
 |\rho_t H(z)-H(z)|&\le\int |H(z+t\xi)-H(z)|\Psi(\xi)\,dV(\xi)\le Ct^\eta,\\
 |D^\ell\rho_t H(z)|
 &\le t^{\eta-\ell}[H]_{C^{0,\eta}(\C^n)}
 \int|\xi|^\eta|D^\ell\Psi(\xi)|\,dV(\xi)\le Ct^{\eta-\ell}.
\end{align*}

We first prove inequality~\eqref{eq:collartrace}. Choose a smooth function $0\le\chi\le1$ on $\mathbb R$ with $\chi=0$ on $(-\infty,1/2]$ and $\chi=1$ on $[1,\infty)$. We set $\chi_\varepsilon=\chi(d_\partial/\varepsilon)$. For small $\varepsilon>0$, we have $\chi_\varepsilon\in C_c^\infty(\Omega)$,
$$
 \operatorname{supp}\nabla\chi_\varepsilon\subset V_{2\varepsilon},\qquad
 \varepsilon|\nabla\chi_\varepsilon|+\varepsilon^2|\Delta\chi_\varepsilon|\le C.
$$
Since $\operatorname{Vol}(V_{2\varepsilon})\le C\varepsilon$, by integration by parts we obtain
\begin{align*}
 (\Delta u)(\Omega_\varepsilon)
 &\le\int_\Omega\chi_\varepsilon\,d(\Delta u)\\
 &=\int_{V_{2\varepsilon}}(u-\rho_\varepsilon H)\Delta\chi_\varepsilon\,dV
   -\int_{V_{2\varepsilon}}\nabla \rho_\varepsilon H\cdot\nabla\chi_\varepsilon\,dV\\
 &\le C\varepsilon^{-2}\int_{V_{2\varepsilon}}|u-H|\,dV+C\varepsilon^{\eta-1}.
\end{align*}
For $\eta=0$, we have $\int_{V_{2\varepsilon}}|u|\,dV\le C\varepsilon$. If $|u-H|\le C d_\partial^\beta$, then $\int_{V_{2\varepsilon}}|u-H|\,dV\le C\varepsilon^{1+\beta}$. In the remaining case, $|u-H|\le-v_0$ on $V_{2\varepsilon}$. Since $-\rho\le C d_\partial$ and $|\nabla\rho|\ge c>0$ there, we have
$$
 \Delta(e^{\rho/\varepsilon}-1)
 =e^{\rho/\varepsilon}\left(\frac{\Delta\rho}{\varepsilon}
     +\frac{|\nabla\rho|^2}{\varepsilon^2}\right)
 \ge c\varepsilon^{-2}.
$$
Since $v_0,\rho,e^{\rho/\varepsilon}-1\in\Ezero(\Omega)$ and $\ddc\rho\ge\omega_0$, it follows from integration by parts (see \cite[p.~166]{Cegrell2004}) and Corollary~\ref{lem:mixedmass} that
\begin{align*}
 \varepsilon^{-2}\int_{V_{2\varepsilon}}|u-H|\,dV
 &\le C\int_\Omega(-v_0)\,\ddc(e^{\rho/\varepsilon}-1)\wedge(\ddc\rho)^{n-1}\\
 &=C\int_\Omega(1-e^{\rho/\varepsilon})\,\ddc v_0\wedge(\ddc\rho)^{n-1}\\
 &\le C M(v_0)^{1/n}M(\rho)^{(n-1)/n}.
\end{align*}
Hence, we obtain inequality~\eqref{eq:collartrace}.

We now prove inequality~\eqref{eq:collarfunctional}. For $f\in\{u,\varphi\}$, we set
$$
 \widetilde f=\varepsilon^{1-\eta/2}(f-\rho_{\sqrt\varepsilon}H)+A(\rho-2\varepsilon).
$$
By the second derivative estimate with $t=\sqrt\varepsilon$, we have
$$
 \varepsilon^{1-\eta/2}\ddc\rho_{\sqrt\varepsilon}H
 \le C\varepsilon^{1-\eta/2}(\sqrt\varepsilon)^{\eta-2}\omega_0=C\omega_0 .
$$
Since $\ddc\rho\ge\omega_0$, we may fix $A>0$ independent of $\varepsilon$ so that $\widetilde f$ is psh. On $\{d_\partial\le2\varepsilon\}$, we have $f=u$. For $\eta>0$, we use $v_0\le u-H\le0$ and $|\rho_{\sqrt\varepsilon}H-H|\le C\varepsilon^{\eta/2}$. For $\eta=0$, we use $H=v_0=0$ and $|u|\le C$. In either case, for $A$ sufficiently large,
$$
 v_0-A\varepsilon\le\varepsilon^{1-\eta/2}(f-\rho_{\sqrt\varepsilon}H)\le A\varepsilon .
$$
Hence, we have
$$
 \widetilde f\le-A\varepsilon\quad(d_\partial\le2\varepsilon),\qquad
 \widetilde f\ge v_0+A\rho-3A\varepsilon>v_0+4A\rho
 \quad(\varepsilon<d_\partial\le2\varepsilon).
$$
We set
$$
 f_\varepsilon=
 \begin{cases}
 \widetilde f,&d_\partial>2\varepsilon,\\
 \max\{\widetilde f,v_0+4A\rho\},&d_\partial\le2\varepsilon .
 \end{cases}
$$
It follows that $f_\varepsilon$ is psh and $f_\varepsilon=v_0+4A\rho$ near $\partial\Omega$. By the maximum principle, $f_\varepsilon\le0$. Since $v_0+4A\rho\in\Ezero(\Omega)$ by Corollary~\ref{lem:mixedmass}, it follows from Stokes' formula that, for $k\ge1$,
$$
 \max\{f_\varepsilon,-k\}\in\Ezero(\Omega),\qquad
 M(\max\{f_\varepsilon,-k\})=M(v_0+4A\rho)<\infty .
$$
Hence, $f_\varepsilon\in\F(\Omega)$ and $M(f_\varepsilon)=M(v_0+4A\rho)$ by Proposition~5.1 of \cite{Cegrell2004} with $h=-1$. On $\{u>-\infty\}$, we have
$$
 \varphi_\varepsilon-u_\varepsilon=\varepsilon^{1-\eta/2}(\varphi-u).
$$
Since $dV$ and $\mu_r$ vanish on $\{u=-\infty\}$, it follows from inequality~\eqref{eq:measure} that
\begin{align*}
 \int_{\{u>-\infty\}}(\varphi-u)\,d\mu_r
 &\le C\varepsilon^{-(1-\eta/2)}\|\varphi_\varepsilon-u_\varepsilon\|_{L^1(dV)}^\kappa\\
 &=C\varepsilon^{-(1-\eta/2)(1-\kappa)}\|\varphi-u\|_{L^1(dV)}^\kappa,
\end{align*}
as desired.
\end{proof}

\Needspace{14\baselineskip}
For approximation by averages on $\mathbb R^d$, see \cite[Theorem~1.1]{DitzianPrymak2010}. We will estimate the modulus of continuity of $u$ on a ball in terms of $|\rho_r u-u|$.

\begin{lemma}\label{lem:localaverageholder}
Let $B\subset\mathbb R^d$ be a ball of radius $R$ and let $u$ be a real-valued locally integrable function on $3B$. Let $0<a\le1$ and $\lambda\ge0$, with $\lambda=0$ if $a=1$. Suppose that, for some $0<r_0<\min\{R,1\}$,
\begin{equation}\label{eq:localaveragehyp}
 |\rho_r u(x)-u(x)|\le Cr^a[\log(e/r)]^\lambda,
 \qquad x\in 2B,\quad 0<r<r_0 .
\end{equation}
Then for $x,y\in B$ with $0<\ell=|x-y|<r_0$, we have
$$
 |u(x)-u(y)|\le
 \begin{cases}
 C'\ell^a[\log(e/\ell)]^\lambda,&0<a<1,\\
 C'\ell\log(e/\ell),&a=1 .
 \end{cases}
$$
\end{lemma}
\begin{proof}
For $x\in B$ and $0<2r<r_0$, we have $B(x,2r)\subset 2B$ and $B(x,3r)\subset 3B$. By Fubini's theorem, $\rho_r\rho_{2r}u=\rho_{2r}\rho_r u$ on $B$. Hence, we have
$$
 \rho_r u-\rho_{2r}u
 =\rho_r(u-\rho_{2r}u)-\rho_{2r}(u-\rho_r u).
$$
It follows from the differentiation formula in Section~\ref{sec:cegrell} and inequality~\eqref{eq:localaveragehyp} that
\begin{equation}\label{eq:averagedifference}
 \|\nabla(\rho_r u-\rho_{2r}u)\|_{L^\infty(B)}
 \le\frac{C}{r}\max_{t\in\{r,2r\}}\|u-\rho_tu\|_{L^\infty(2B)}
 \le Cr^{a-1}[\log(e/r)]^\lambda .
\end{equation}

Let $x,y\in B$ with $0<\ell=|x-y|<r_0$. Choose an integer $m\ge0$ such that $r_0/2\le2^m\ell<r_0$. By the gradient estimate in Section~\ref{sec:cegrell}, we have $\|\nabla\rho_{2^m\ell}u\|_{L^\infty(B)}\le C$. By applying inequalities~\eqref{eq:localaveragehyp} and~\eqref{eq:averagedifference}, we obtain
\begin{align*}
 |u(x)-u(y)|
 &\le 2C\ell^a[\log(e/\ell)]^\lambda+\ell\|\nabla\rho_\ell u\|_{L^\infty(B)}\\
 &\le 2C\ell^a[\log(e/\ell)]^\lambda+C\ell
   +\ell\sum_{j=0}^{m-1}\|\nabla(\rho_{2^j\ell}u-\rho_{2^{j+1}\ell}u)\|_{L^\infty(B)}\\
 &\le C'\ell^a[\log(e/\ell)]^\lambda\sum_{j=0}^m2^{j(a-1)} .
\end{align*}
For $a<1$, the sum is at most $(1-2^{a-1})^{-1}$. For $a=1$, we have $\lambda=0$ and $m+1\le1+\log(r_0/\ell)/\log 2$, as desired.
\end{proof}

\subsection{The Dirichlet problem with prescribed singularities}

We will solve the equation with measure $\mu+(\ddc w)^n$ and prescribe the singularities of $w$.

\begin{lemma}\label{lem:commonexistence}
Let $\Omega\Subset\C^n$ be a bounded hyperconvex domain and let $H\in\PSH^-(\Omega)$ be bounded and maximal. Let $w\in\F(\Omega)$ and $v_0\in\Ezero(\Omega)$. Suppose that $\mu$ is a Borel measure with $0\le\mu\le(\ddc v_0)^n$. Then there is a unique $u\in\F(\Omega,H)$ satisfying
$$
 (\ddc u)^n=\mu+(\ddc w)^n,\qquad
 u\le w+C_K\quad\text{on each compact set }K\Subset\Omega .
$$
Moreover,
$$
 H+v_0+w\le u\le\min\{w,H\}\quad\text{on }\Omega .
$$
\end{lemma}
\begin{proof}
By Corollary~\ref{lem:mixedmass} and positivity of the mixed products, we have
$$
 v_0+w\in\F(\Omega),\qquad
 (\ddc(v_0+w))^n\ge(\ddc v_0)^n+(\ddc w)^n\ge\mu+(\ddc w)^n .
$$
Since $H$ is bounded and maximal, $H\in\E(\Omega)$ and $(\ddc H)^n=0$. By applying Theorem~4.14(3) of \cite{ACCP2009} to the finite measure $\mu+(\ddc w)^n$ with subsolution $v_0+w$, we obtain $u\in\E(\Omega)$ such that
$$
 (\ddc u)^n=\mu+(\ddc w)^n,\qquad H+v_0+w\le u\le H .
$$
Since $v_0+w\in\F(\Omega)$, we have $u\in\F(\Omega,H)$. We observe that
$$
 w\in\mathcal N(\Omega),\qquad u\le0,\qquad
 w\le u+\|H\|_\infty+\|v_0\|_\infty,\qquad
 (\ddc w)^n\le(\ddc u)^n .
$$
By applying the comparison in Section~\ref{sec:cegrell} to $w$ and $u$ with boundary value $0$, we obtain $u\le w$.

Let $\widetilde u\in\F(\Omega,H)$ be another solution satisfying the local upper bound in the statement. For each compact set $K\Subset\Omega$, we have
$$
 \widetilde u\le w+C_K\le u+C_K+\|H\|_\infty+\|v_0\|_\infty
 \quad\text{on }K .
$$
Since $u,\widetilde u\in\mathcal N(\Omega,H)$ and $(\ddc\widetilde u)^n=(\ddc u)^n$, it follows from Theorem~3.5(2) of \cite{ACLR2025} that $\widetilde u=u$, as desired.
\end{proof}

\section{Proofs of the main results}\label{sec:proofs}

\subsection{Local H\"older continuity}

Following the proof of Theorem~3.1 in \cite[p.~343]{Blocki2001}, we use the maps $z\mapsto z+\delta P(z)\xi$. We will choose $P$ so that the comparison function in formula~\eqref{eq:constantcomparison} has the same Monge--Amp\`ere measure as $u$ on $E$. For use in Theorem~\ref{thm:analytic}, we include $E=\varnothing$ in the proofs of this subsection.

\begin{lemma}\label{lem:polynomialregularization}
Let $\Omega\Subset\C^n$ be bounded and hyperconvex and let $u\in\PSH^-(\Omega)$ have a finite pole set $E$. For a holomorphic polynomial $P$ with $P|_E=0$ and $|P|\le1$ on $\Omega$, we set
$$
 \rho_{\delta|P|}u(z)=\rho_{\delta|P(z)|}u(z),\qquad z\in\Omega_\delta.
$$
Then $\rho_{\delta|P|}u\in\PSH^-(\Omega_\delta)$ and
$$
 \int_{\Omega_{2\varepsilon}\setminus Z(P)}
 \frac{\rho_{\delta|P|}u-u}{|P|}\,dV
 \le C\delta^2(\Delta u)(\Omega_\varepsilon),
 \qquad 0<\delta\le\varepsilon,
$$
where $C$ depends only on $n$.

Suppose that $u$ is locally bounded on $\Omega\setminus E$ and satisfies condition \textup{(iii)} of Theorem~\ref{thm:criterion} at each $a_j\in E$.
For every $z_0\in\Omega\setminus E$, there are a holomorphic polynomial $P$ and a ball $B$ centered at $z_0$ such that
\begin{equation}\label{eq:polyradius}
 \begin{gathered}
 3B\Subset\Omega\setminus E,\qquad c_B:=\min_{\overline{2B}}|P|>0,\qquad |P|\le1\quad\text{on }\Omega,\\
 |P(z)|\le |z-a_j|^{2(n+1)k}\qquad(z\in\Omega,\ a_j\in E).
 \end{gathered}
\end{equation}
For all sufficiently small $\delta>0$, we have
\begin{equation}\label{eq:transform}
 u\le \rho_{\delta|P|}u\le\rho_\delta u\quad\text{on }\Omega_\delta,\qquad
 \rho_{c_B\delta}u\le \rho_{\delta|P|}u\quad\text{on }2B.
\end{equation}
For $|z-a_j|<r_0/2$ and $|\xi|\le\delta$, we have
\begin{equation}\label{eq:localbarrier}
 \begin{aligned}
  u(z+P(z)\xi)&\le\rho_{|z-a_j|^k}u(z)+C\delta,\\
  \rho_{|z-a_j|^k}u(z)+2h_j(z)&\le w_j(z)+C .
 \end{aligned}
\end{equation}
Let $\varphi\in\PSH^-(\Omega)$ satisfy $u\le\varphi$ on $\Omega$ and $\varphi(z)\le\rho_{|z-a_j|^k}u(z)+C$ in a neighborhood of each $a_j$. Then $\{\varphi=-\infty\}=E$ and
\begin{equation}\label{eq:polarpreservation}
 \1_E(\ddc\varphi)^n=\1_E(\ddc u)^n.
\end{equation}
\end{lemma}
\begin{proof}
Fix $\delta>0$. By the radial symmetry of $\Psi$ and the submean inequality, we have
$$
 \rho_{\delta|P|}u(z)
 =\int_{B(0,1)}u(z+\delta P(z)\xi)\Psi(\xi)\,dV(\xi)\ge u(z),
 \qquad z\in\Omega_\delta .
$$
Indeed, if $P(z)\ne0$, we use the change of variables $\xi\mapsto P(z)\xi/|P(z)|$. If $P(z)=0$, the integral equals $u(z)$. For each $\xi\in B(0,1)$, the map $z\mapsto z+\delta P(z)\xi$ is holomorphic. By Fatou's lemma and Tonelli's theorem, the integral is upper semicontinuous and satisfies the submean inequality on each complex line. Since $\rho_{\delta|P|}u\ge u$, we obtain $\rho_{\delta|P|}u\in\PSH^-(\Omega_\delta)$.

Let $0<\delta\le\varepsilon$ and $z\in\Omega_{2\varepsilon}\setminus Z(P)$. By Jensen's formula for the real Laplacian and the monotonicity of spherical means, we have
\begin{align*}
 0\le\frac{\rho_{\delta|P|}u(z)-u(z)}{|P(z)|}
 &\le\frac{1}{2n|P(z)|}\int_0^{\delta|P(z)|}
 \frac{t\,(\Delta u)(B(z,t))}{\operatorname{Vol}(B(z,t))}\,dt\\
 &\le\frac{\delta}{2n}\int_0^\delta
 \frac{(\Delta u)(B(z,t))}{\operatorname{Vol}(B(z,t))}\,dt ,
\end{align*}
since $t/|P(z)|\le\delta$ in the first integral and $|P(z)|\le1$. For $z\in\Omega_{2\varepsilon}$ and $0<t\le\delta$, we have $B(z,t)\subset\Omega_\varepsilon$. By applying Tonelli's theorem, we obtain
\begin{align*}
 \int_{\Omega_{2\varepsilon}\setminus Z(P)}
 \frac{\rho_{\delta|P|}u-u}{|P|}\,dV
 &\le\frac{\delta}{2n}\int_0^\delta\int_{\Omega_\varepsilon}
 \frac{\operatorname{Vol}(B(y,t)\cap\Omega_{2\varepsilon})}{\operatorname{Vol}(B(y,t))}
 \,d(\Delta u)(y)\,dt\\
 &\le\frac{\delta^2}{2n}(\Delta u)(\Omega_\varepsilon).
\end{align*}

For $z_0\in\Omega\setminus E$, we set
$$
 P(z)=\prod_{a\in E}
 \left(\frac{\langle z-a,z_0-a\rangle}
 {(1+\operatorname{diam}\Omega)|z_0-a|}\right)^{2(n+1)k},
$$
where the Hermitian product is linear in the first variable. If $E=\varnothing$, the empty product is $P=1$. Since $P(z_0)>0$ and
$$
 \frac{|\langle z-a,z_0-a\rangle|}{(1+\operatorname{diam}\Omega)|z_0-a|}
 \le\frac{|z-a|}{1+\operatorname{diam}\Omega}\le\min\{1,|z-a|\},
$$
we obtain condition~\eqref{eq:polyradius} for every sufficiently small ball $B$ centered at $z_0$. It follows from $c_B\delta\le\delta|P(z)|\le\delta$ on $2B$ and the monotonicity of radial means that inequalities~\eqref{eq:transform} hold for all sufficiently small $\delta$.

Fix $j$ and let $0<|z-a_j|<r_0/2$. We set $t=|z-a_j|^k$. For $|\xi|\le\delta\le1$, it follows from condition~\eqref{eq:polyradius} that
$$
 |P(z)\xi|\le\delta t^{2n+2}\le t<r_0/2,\qquad
 [z,z+P(z)\xi]\subset B(a_j,r_0).
$$
By applying the submean inequality and the gradient estimate in Section~\ref{sec:cegrell} on $B(a_j,r_0)$, we obtain
\begin{align*}
 u(z+P(z)\xi)&\le\rho_t u(z+P(z)\xi)\\
 &\le\rho_t u(z)+Ct^{-2n-1}|P(z)\xi|
 \le\rho_t u(z)+C\delta t\le\rho_t u(z)+C\delta .
\end{align*}
It follows from the submean inequality for $h_j$ and inequalities~\eqref{eq:modelcomparison} and~\eqref{eq:modelaverage} that
$$
 \rho_tu(z)+2h_j(z)\le\rho_t(u+h_j)(z)+h_j(z)
 \le\rho_t w_j(z)+h_j(z)\le w_j(z)+C.
$$
At $z=a_j$, we have $P(a_j)=0$ and $\rho_0u(a_j)=u(a_j)=-\infty$.

We have $u\le\varphi\le0$ and $\varphi(a_j)\le\rho_0 u(a_j)+C=-\infty$ for each $j$. Hence, $\{\varphi=-\infty\}=E$ and $\varphi\in\E(\Omega)$ by Proposition~\ref{prop:massorder}. In a neighborhood of $a_j$, it follows from inequalities~\eqref{eq:localbarrier} that
$$
 \varphi+2h_j-C\le w_j,\qquad 2h_j-C\in\Ea(U_j)
$$
for some $C>0$. By applying Lemmas~4.1 and~4.12 of \cite{ACCP2009} on a sufficiently small ball centered at $a_j$ and using identity~\eqref{eq:modelpolar}, we obtain
\begin{align*}
 (\ddc u)^n(\{a_j\})=(\ddc w_j)^n(\{a_j\})
 &\le(\ddc(\varphi+2h_j-C))^n(\{a_j\})\\
 &=(\ddc\varphi)^n(\{a_j\})\le(\ddc u)^n(\{a_j\}).
\end{align*}
By summing over $j$, we obtain identity~\eqref{eq:polarpreservation}, as desired.
\end{proof}

Let $u,P,B$ be as in the second part of Lemma~\ref{lem:polynomialregularization}. Choose $0<\delta\le\varepsilon$ so small that $E\cup\overline{2B}\subset\Omega_{3\varepsilon}$. Suppose that $t\ge0$ satisfies
$$
 u(z+P(z)\xi)\le u(z)+t\qquad (2\varepsilon<d_\partial(z)<3\varepsilon,\ |\xi|\le\delta).
$$
Following \cite[formula~\textup{(4-48)}]{Nguyen2020}, we set
\begin{equation}\label{eq:constantcomparison}
 \varphi=\begin{cases}
 \max\{u,\rho_{\delta|P|}u-t\},&\text{on }\Omega_{2\varepsilon},\\
 u,&\text{on }\Omega\setminus\Omega_{2\varepsilon}.
 \end{cases}
\end{equation}
For a fixed $\xi$ with $|\xi|\le\delta$, we also use formula~\eqref{eq:constantcomparison} with $u(z+P(z)\xi)$ in place of $\rho_{\delta|P|}u(z)$. In either case the maximum equals $u$ on $\{2\varepsilon<d_\partial<3\varepsilon\}$. Hence, $\varphi\in\PSH^-(\Omega)$ and $\varphi=u$ on $V_{3\varepsilon}$. By inequalities~\eqref{eq:localbarrier}, we have, for $|z-a_j|<r_0/2$,
$$
 u(z)\le\varphi(z)\le\sup_{|\xi|\le\delta}u(z+P(z)\xi)
 \le\rho_{|z-a_j|^k}u(z)+C\delta .
$$
It follows from Lemma~\ref{lem:polynomialregularization} that $\{\varphi=-\infty\}=E$ and identity~\eqref{eq:polarpreservation} holds. If $u\in\F(\Omega)$, then $\varphi\in\F(\Omega)$ and $M(\varphi)\le M(u)$ by Proposition~\ref{prop:massorder}.

\begin{subequations}
For the average in formula~\eqref{eq:constantcomparison}, we have $\varphi=u$ on $Z(P)$ and $0\le\varphi-u\le\rho_{\delta|P|}u-u$ on $\Omega_{2\varepsilon}\setminus Z(P)$. Since $|P|\le1$, it follows from Lemma~\ref{lem:polynomialregularization} that
\begin{equation}\label{eq:jensenerror}
 \|\varphi-u\|_{L^1(dV)}
 \le\int_{\Omega_{2\varepsilon}\setminus Z(P)}
 \frac{\varphi-u}{|P|}\,dV
 \le C\delta^2(\Delta u)(\Omega_\varepsilon).
\end{equation}
If $\mu_r$ satisfies inequality~\eqref{eq:stabilityexpcap} and $\int_{\Omega\setminus E}(\varphi-u)\,d\mu_r\le I$ for some $0<I\le1$, it follows from inequalities~\eqref{eq:transform} and~\eqref{eq:stabilitylog} that
\begin{equation}\label{eq:averagecomparison}
 0\le\rho_{c_B\delta}u-u\le\varphi-u+t
 \le C I^{1/(n+1)}[\log(e/I)]^{n/(n+1)}+t\quad\text{on }2B.
\end{equation}
\end{subequations}

\begin{proof}[Proof of Theorem~\ref{thm:criterion} and the first assertion of Remark~\ref{rem:criterionexponents}]
\smallskip\noindent\emph{Step 1.} We will prove a boundary estimate and choose $t$ in formula~\eqref{eq:constantcomparison}.
Let $\rho<0$ be a smooth defining function with $\ddc\rho\ge c\omega_0$ on $\Omega$. Choose $0<r_1<1$ such that $V_{2r_1}\cap E=\varnothing$, $u\le H$ on $V_{2r_1}$ and $H\in C^{0,\eta}(\overline{V_{2r_1}})$. For this estimate we only need $\mu_r\le(\ddc v)^n+C\,dV$ on $V_{r_1}$. In condition \textup{(ii)} we may take $C=0$.

It follows from condition \textup{(i)} and boundary condition~\eqref{eq:boundary} that $u$ is bounded on $V_{r_1}$. For $A>0$ sufficiently large, we have
\begin{align*}
 H+v+A\rho&\le u &&(r_1/2\le d_\partial\le r_1),\\
 \lim_{\Omega\ni z\to\xi}(H+v+A\rho-u)(z)&=0 &&(\xi\in\partial\Omega),\\
 (\ddc(H+v+A\rho))^n&\ge(\ddc v)^n+A^n(\ddc\rho)^n\\
 &\ge\mu_r=(\ddc u)^n &&\text{on }V_{r_1} .
\end{align*}
By applying the comparison principle on $V_{r_1}$, we obtain
$$
 0\le H-u\le-v-A\rho\le C(d_\partial^\alpha+d_\partial).
$$
Since $v,\rho\in\Ezero(\Omega)$, we have $v+A\rho\in\Ezero(\Omega)$ by Corollary~\ref{lem:mixedmass}. For $\beta$ as in Remark~\ref{rem:criterionexponents}, we obtain
\begin{equation}\label{eq:boundaryrate}
 0\le H-u\le C d_\partial^\beta\qquad\text{near }\partial\Omega .
\end{equation}

Fix $\kappa$ as in Remark~\ref{rem:criterionexponents} and $z_0\in\Omega\setminus E$. Choose $P,B$ as in Lemma~\ref{lem:polynomialregularization}. For $0<\delta\le\varepsilon$ sufficiently small, inequality~\eqref{eq:boundaryrate} holds on $V_{4\varepsilon}\subset V_{r_1}$. If $2\varepsilon<d_\partial(z)<3\varepsilon$ and $|\xi|\le\delta$, then $z+P(z)\xi\in V_{4\varepsilon}$. Hence, we have
$$
 u(z+P(z)\xi)-u(z)\le H(z+P(z)\xi)-H(z)+Cd_\partial(z)^\beta
 \le C_0(\delta^\eta+\varepsilon^\beta).
$$
Thus we may take $t=C_0(\delta^\eta+\varepsilon^\beta)$ in formula~\eqref{eq:constantcomparison}, with $C_0$ independent of $\delta$ and $\varepsilon$.

\smallskip\noindent\emph{Step 2.} We will estimate $\int_{\Omega\setminus E}(\varphi-u)\,d\mu_r$.
By applying inequalities~\eqref{eq:jensenerror} and~\eqref{eq:collartrace} with $v_0=v+A\rho$, we obtain
$$
 \|\varphi-u\|_{L^1(dV)}\le C\delta^2\varepsilon^{\eta-1}.
$$
It thus follows from inequality~\eqref{eq:collarfunctional} that
\begin{equation}\label{eq:masserror}
 \int_{\Omega\setminus E}(\varphi-u)\,d\mu_r
 \le C\varepsilon^{-(1-\eta/2)(1-\kappa)}
          (\delta^2\varepsilon^{\eta-1})^\kappa
 = C\delta^{2\kappa}\varepsilon^{(1+\kappa)\eta/2-1}=:I .
\end{equation}

\smallskip\noindent\emph{Step 3.} We will estimate $\rho_{c_B\delta}u-u$ on $2B$. By Corollary~\ref{cor:capdomination} with $g=0$, $\mu_r$ satisfies inequality~\eqref{eq:stabilityexpcap}. Since $(1+\kappa)\eta\le2$ and $\varepsilon<1$, it follows from the definition of $I$ in inequality~\eqref{eq:masserror} that
$$
 I\ge C\delta^{2\kappa},
 \qquad \log(e/I)\le C'\log(e/\delta).
$$
For $I\le1$, by applying inequality~\eqref{eq:averagecomparison} with $t$ as in Step~1, we obtain
\begin{equation}\label{eq:gap}
 0\le\rho_{c_B\delta}u-u
 \le C\left(\delta^\eta+\varepsilon^\beta+
       \big(I[\log(e/\delta)]^n\big)^{1/(n+1)}\right)
 \quad\text{on }2B .
\end{equation}
Fix $\gamma$ as in the first assertion of Remark~\ref{rem:criterionexponents} and take $\varepsilon=\delta^{\gamma/\beta}$. Then $\delta\le\varepsilon$ and $\delta^\eta\le\varepsilon^\beta=\delta^\gamma$. By the strict inequality for $\gamma$, we have
$$
 \frac{I[\log(e/\delta)]^n}{\delta^{(n+1)\gamma}}
 = C\delta^{2\kappa-(\gamma/\beta)[(n+1)\beta+1-(1+\kappa)\eta/2]}[\log(e/\delta)]^n
 \longrightarrow0\quad(\delta\downarrow0).
$$
Hence, $I\to0$. It follows from inequality~\eqref{eq:gap} that $0\le\rho_{c_B\delta}u-u\le C\delta^\gamma$ on $2B$ for small $\delta$. Since $\gamma<2\kappa/(n+1)\le1$, by applying Lemma~\ref{lem:localaverageholder} with $r=c_B\delta$, we obtain $u\in C^{0,\gamma}(B)$.
For a compact set $K\Subset\Omega\setminus E$, choose a finite cover by such balls $B_i$ and let $r_*>0$ be a Lebesgue number of the cover. For $x,y\in K$, we have
$$
 |u(x)-u(y)|\le
 \max\!\left\{\max_i[u]_{C^{0,\gamma}(B_i)},\,2r_*^{-\gamma}\sup_K|u|\right\}|x-y|^\gamma .
$$

\Needspace{6\baselineskip}
For Theorem~\ref{thm:criterion}, we take $\beta=\alpha$ and $\kappa=\kappa_n(\alpha)$ by Lemma~\ref{lem:functionalexplicit}. By formula~\eqref{eq:explicitkappa}, we have
$$
 \frac{2\alpha\kappa_n(\alpha)}{(n+1)\alpha+1-\tfrac12(1+\kappa_n(\alpha))\eta}
 \le\frac{2\kappa_n(\alpha)}{n+1}\le\frac{\alpha}{n+1}<\alpha,
$$
and hence we obtain the estimate for every $\gamma$ satisfying condition~\eqref{eq:criterionexplicit}, as desired.
\end{proof}

\begin{remark}\label{rem:criterionlog}
Under the hypotheses of Theorem~\ref{thm:criterion}, suppose that
$$
 \gamma=\frac{2\alpha\kappa_n(\alpha)}{(n+1)\alpha+1-\tfrac12(1+\kappa_n(\alpha))\eta}\le\eta.
$$
Then for each compact set $K\Subset\Omega\setminus E$ we have
$$
 |u(x)-u(y)|\le C_K r^\gamma[\log(e/r)]^{n\gamma/(2\kappa_n(\alpha))},
 \qquad x,y\in K,\quad 0<r=|x-y|\ \text{sufficiently small}.
$$
Indeed, take $\beta=\alpha$, $\kappa=\kappa_n(\alpha)$ and $\varepsilon^\alpha=\delta^\gamma[\log(e/\delta)]^{n\gamma/(2\kappa)}$. Since $\gamma<\alpha$, we have $\delta\le\varepsilon$ for small $\delta$. By the definition of $\gamma$ and inequality~\eqref{eq:masserror}, we have
$$
 \frac{I[\log(e/\delta)]^n}{\varepsilon^{(n+1)\alpha}}
 =C\frac{\delta^{2\kappa}[\log(e/\delta)]^n}{(\varepsilon^\alpha)^{2\kappa/\gamma}}=C .
$$
Since $\delta^\eta\le\varepsilon^\alpha$ and $I\le1$ for small $\delta$, it follows from inequality~\eqref{eq:gap} that
$$
 0\le\rho_{c_B\delta}u-u\le C\varepsilon^\alpha
 =C\delta^\gamma[\log(e/\delta)]^{n\gamma/(2\kappa)}
 \quad\text{on }2B .
$$
It thus follows from Lemma~\ref{lem:localaverageholder} and the finite cover in Step~3 that the estimate holds on $K$.
\end{remark}

\begin{proof}[Proof of Theorem~\ref{thm:purecriterion}]
Fix $z_0\in\Omega\setminus E$ and choose $P,B,c_B$ as in Lemma~\ref{lem:polynomialregularization}. Since $\mu_r=0$, we may take $v=0$ and $\alpha=\beta=1$ in Step~1 of the proof of Theorem~\ref{thm:criterion}. With $\varepsilon=\delta$, we may take $t=C\delta^\eta$ in formula~\eqref{eq:constantcomparison}, since $\delta+\delta^\eta\le2\delta^\eta$.

Fix $|\xi|\le\delta$ and use $u(z+P(z)\xi)$ in place of the average. By identity~\eqref{eq:polarpreservation} and Lemma~\ref{lem:stability} with $\mu_r=0$, we have $u\le\varphi\le u$. Hence, we obtain
$$
 u(z+P(z)\xi)\le u(z)+C\delta^\eta,
 \qquad z\in\Omega_{2\delta},\quad |\xi|\le\delta .
$$
For distinct $x,y\in B$ sufficiently close, take $\delta=|x-y|/c_B$ and $\xi=(y-x)/P(x)$. Since $|P(x)|\ge c_B$, we have $|\xi|\le\delta$ and $x+P(x)\xi=y$. By interchanging $x$ and $y$, we obtain
\begin{equation*}
 |u(x)-u(y)|\le C c_B^{-\eta}|x-y|^\eta.\qedhere
\end{equation*}
\end{proof}

\Needspace{6\baselineskip}
We next consider solutions with zero boundary values on bounded hyperconvex domains.

\begin{proposition}\label{prop:hyperconvex}
Let $\Omega\Subset\C^n$ be bounded and hyperconvex. Let $u\in\F(\Omega)$ have a finite pole set $E$, possibly empty. Assume that $u$ is locally bounded on $\Omega\setminus E$ and satisfies condition \textup{(iii)} of Theorem~\ref{thm:criterion} at each point of $E$. Suppose that $\mu_r$ satisfies inequality~\eqref{eq:extendfunctional} for some $0<\kappa\le1$ and that, for some $\beta>0$,
$$
 -C d_\partial^\beta\le u\le0\qquad\text{near }\partial\Omega.
$$
Then $u\in C^{0,\gamma}_{\loc}(\Omega\setminus E)$ for every $\gamma$ satisfying
$$
 0<\gamma<\min\left\{1,\frac{\beta\kappa}{n+1}\right\}.
$$
If $(\Delta u)(\Omega)<\infty$, the conclusion holds for every $\gamma$ satisfying
$$
 0<\gamma\le\beta,\qquad \gamma<\frac{2\kappa}{n+1}.
$$
\end{proposition}
\begin{proof}
Since $u\in\F(\Omega)$ is locally bounded on $\Omega\setminus E$, $\mu_r$ vanishes on pluripolar sets and $\mu_r(\Omega)\le M(u)<\infty$. It follows from Corollary~\ref{cor:capdomination} that $\mu_r$ satisfies inequality~\eqref{eq:stabilityexpcap}.

Fix $z_0\in\Omega\setminus E$ and choose $P,B,c_B$ as in Lemma~\ref{lem:polynomialregularization}. For $2\delta<d_\partial(z)<3\delta$ and $|\xi|\le\delta$, we have
$$
 u(z+P(z)\xi)-u(z)\le-u(z)\le C(3\delta)^\beta .
$$
Hence, we may take $\varepsilon=\delta$ and $t=C_0\delta^\beta$ in formula~\eqref{eq:constantcomparison}.
For $|\xi|\le1$, we have $\Omega_{3\delta}\subset\Omega_{2\delta}+\delta\xi\subset\Omega$. Since $u\le0$, it follows from inequality~\eqref{eq:transform} and Fubini's theorem that
\begin{align*}
 \|\varphi-u\|_{L^1(dV)}
 &\le\int_{\Omega_{2\delta}}(\rho_\delta u-u)\,dV\\
 &\le\int_{\Omega_{3\delta}}u\,dV-\int_{\Omega_{2\delta}}u\,dV
 =\int_{\Omega_{2\delta}\setminus\Omega_{3\delta}}(-u)\,dV
 \le C\delta^\beta .
\end{align*}
If $(\Delta u)(\Omega)<\infty$, we also have $\|\varphi-u\|_{L^1(dV)}\le C\delta^2$ by inequality~\eqref{eq:jensenerror}. Since $M(\varphi)\le M(u)$, by applying inequality~\eqref{eq:measure} with $M=1+M(u)$, we obtain
\begin{equation}\label{eq:hyperfunctional}
 \int_{\Omega\setminus E}(\varphi-u)\,d\mu_r
 \le C\|\varphi-u\|_{L^1(dV)}^\kappa
 \le C'\delta^{(n+1)a},
\end{equation}
where $a=\beta\kappa/(n+1)$ in general and $a=2\kappa/(n+1)$ if $(\Delta u)(\Omega)<\infty$. By inequalities~\eqref{eq:hyperfunctional} and~\eqref{eq:averagecomparison} with $I=C'\delta^{(n+1)a}$, we obtain
\begin{equation}\label{eq:hypercomparison}
 0\le\rho_{c_B\delta}u-u
 \le C_0\delta^\beta+C\delta^a[\log(e/\delta)]^{n/(n+1)}
 \quad\text{on }2B .
\end{equation}
In each case, $\gamma\le\beta$ and $\gamma<a$. It follows from inequality~\eqref{eq:hypercomparison} that $\rho_{c_B\delta}u-u\le C\delta^\gamma$ on $2B$. By applying Lemma~\ref{lem:localaverageholder} with $r=c_B\delta$ and exponent $\gamma<1$, we obtain $u\in C^{0,\gamma}(B)$, as desired.
\end{proof}

\begin{proof}[Proof of the last assertion of Remark~\ref{rem:criterionexponents}]
Suppose that $H$ is pluriharmonic on a neighborhood of $\bar\Omega$. By boundary condition~\eqref{eq:boundary} and the maximum principle, $u\le u-H\le0$. Hence, $u-H\in\E(\Omega)$ by Proposition~\ref{prop:massorder}. For each $s>0$, we have $u-H\ge-s$ near $\partial\Omega$. By maximality, the smallest maximal psh majorant of $u-H$ lies between $-s$ and $0$ on $\Omega$ and is therefore zero. Since $\ddc H=0$, we have
$$
 M(u-H)=M(u)=\mu_r(\Omega)+(\ddc u)^n(E)\le M(v)+(\ddc u)^n(E)<\infty .
$$
It thus follows from Theorem~2.1 of \cite{Cegrell2008} and Corollary~\ref{lem:mixedmass} that $u-H\in\F(\Omega)$ and $(\Delta(u-H))(\Omega)<\infty$. On $U_j$, we have $(u-H)+(h_j+H)=u+h_j\le w_j$.
Since $(\ddc(h_j+H))^n=(\ddc h_j)^n$, we have $h_j+H\in\Ea(U_j)$. Inequality~\eqref{eq:modelaverage} holds with $h_j+H$ in place of $h_j$ since $H\le0$. By inequality~\eqref{eq:boundaryrate} and Proposition~\ref{prop:hyperconvex}, we obtain $u-H\in C^{0,\gamma}_{\loc}(\Omega\setminus E)$ for $0<\gamma\le\beta$ and $\gamma<2\kappa/(n+1)$. Since $H$ is smooth, the same holds for $u$, as desired.
\end{proof}

\subsection{Prescribed isolated singularities}

For Green functions with isolated singularities, see \cite[Section~5.2]{Rashkovskii2006} and \cite[Example~3.2(3)]{Rashkovskii2022}.

\begin{lemma}\label{lem:localgreen}
Let $\Omega\Subset\C^n$ be bounded and hyperconvex. Let $E=\{a_1,\ldots,a_N\}\subset\Omega$ consist of $N\ge0$ distinct points. For each $j$, let $w_j\in\E(U_j)$ on a hyperconvex neighborhood $U_j$ of $a_j$, with $w_j(a_j)=-\infty$ and $w_j$ locally bounded on $U_j\setminus\{a_j\}$. We set
$$
 G_j=\left(\sup\{f\in\PSH^-(\Omega):f(z)\le w_j(z)+O(1)\text{ as }z\to a_j\}\right)^* .
$$
Let $w$ be the largest nonpositive psh function on $\Omega$ satisfying $w\le G_j$ for $1\le j\le N$.
Then $w\in\F(\Omega)$, $w$ is locally bounded on $\Omega\setminus E$ and $w$ tends to zero at every boundary point. Moreover,
$$
 w(z)=G_j(z)+O(1)\quad(z\to a_j),\qquad
 (\ddc w)^n=\sum_{j=1}^N(\ddc w_j)^n(\{a_j\})\,\delta_{a_j}.
$$
\end{lemma}
\begin{proof}
For $N=0$, we have $w=0$. Suppose that $N\ge1$. By \cite[Section~5.2, before Proposition~5.6]{Rashkovskii2006}, each $w_j$ extends from a neighborhood of $a_j$ to a psh function on $\C^n$ locally bounded outside $a_j$. It follows from inequality~(5.8) and Proposition~5.6 of \cite{Rashkovskii2006} that $G_j$ is locally bounded on $\Omega\setminus\{a_j\}$ and tends to zero at every boundary point. By applying Lemma~1.1 of \cite{Rashkovskii2015} to $w_j\in\E(U_j)$, we obtain
$$
 G_j\in\F(\Omega),\qquad
 (\ddc G_j)^n=(\ddc w_j)^n(\{a_j\})\,\delta_{a_j}.
$$
By Corollary~\ref{lem:mixedmass} and the definition of $w$, we have
$$
 \sum_{j=1}^N G_j\in\F(\Omega),\qquad \sum_{j=1}^N G_j\le w\le\min_{1\le j\le N}G_j\le0 .
$$
Hence, $w\in\F(\Omega)$ by Proposition~\ref{prop:massorder}, $w$ is locally bounded on $\Omega\setminus E$ and $\lim_{z\to\partial\Omega}w(z)=0$. By applying the estimate for psh minorants in Section~\ref{sec:cegrell} with $\nu=\sum_j(\ddc G_j)^n$, we obtain $(\ddc w)^n=0$ on $\Omega\setminus E$.

For each $j$, we have
$$
 \sum_{k\ne j}G_k(z)\le w(z)-G_j(z)\le0\qquad(z\in\Omega\setminus E).
$$
Since each $G_k$ with $k\ne j$ is bounded in a neighborhood of $a_j$, we obtain $w=G_j+O(1)$ as $z\to a_j$. It thus follows from Lemma~3.2 of \cite{ACLR2025} that
$$
 (\ddc w)^n(\{a_j\})=(\ddc G_j)^n(\{a_j\})=(\ddc w_j)^n(\{a_j\}),
$$
as desired.
\end{proof}

\begin{proof}[Proof of Theorem~\ref{thm:localmodels} and Corollary~\ref{cor:purepoles}]
For existence and uniqueness, we only require $v\in\Ezero(\Omega)$ and $0\le\mu_r\le(\ddc v)^n$. We allow $N=0$. Let $G_j$ and $w$ be as in Lemma~\ref{lem:localgreen}. Since $H$ is maximal and bounded near $\partial\Omega$, it is bounded on $\Omega$. By applying Lemma~\ref{lem:commonexistence} with $v_0=v$ and $\mu=\mu_r$, we obtain $u\in\F(\Omega,H)$ satisfying the equation in problem~\eqref{eq:prescribed} and
\begin{equation}\label{eq:sandwich}
 w-\|H\|_\infty-\|v\|_\infty\le H+v+w\le u\le\min\{w,H\}.
\end{equation}

It follows from inequality~\eqref{eq:sandwich} and Lemma~\ref{lem:localgreen} that $u$ is locally bounded on $\Omega\setminus E$ and
\begin{align*}
 u(z)&=G_j(z)+O(1) &&(z\to a_j),\\
 0\le H-u&\le-v-w\longrightarrow0 &&(z\to\partial\Omega).
\end{align*}
Let $\widetilde u\in\F(\Omega,H)$ be any solution of problem~\eqref{eq:prescribed}. Since $\widetilde u\le0$ and $\widetilde u=w_j+O(1)$ as $z\to a_j$, we have $\widetilde u\le G_j$ for each $j$. Hence, $\widetilde u\le w$ by the definition of $w$. By uniqueness in Lemma~\ref{lem:commonexistence}, we obtain $\widetilde u=u$. Thus problem~\eqref{eq:prescribed} has a solution if and only if
$$
 G_j(z)=w_j(z)+O(1)\qquad(z\to a_j,\ 1\le j\le N).
$$
In this case we may take $g_j=G_j$, since $G_j$ is locally bounded and maximal on $\Omega\setminus\{a_j\}$. Conversely, suppose that $w_j=g_j+O(1)$ as $z\to a_j$ with $g_j$ as in the theorem. Since $w_j$ and $g_j$ define the same envelope, it follows from Remark~4.2(1) of \cite{Rashkovskii2006} that
$$
 G_j(z)=g_j(z)+O(1)=w_j(z)+O(1)\qquad(z\to a_j).
$$

Suppose now that $u$ solves problem~\eqref{eq:prescribed} and that inequality~\eqref{eq:modelaverage} holds. Since $u=w_j+O(1)$ as $z\to a_j$, $h_j\le0$ and $\mu_r(E)=0$, we have, on sufficiently small pairwise disjoint balls centered at the $a_j$,
$$
 u+h_j-C\le w_j,\qquad
 (\ddc w_j)^n(\{a_j\})=(\ddc u)^n(\{a_j\}).
$$
Since $h_j-C\in\Ea(U_j)$ and $h_j-C\le h_j$, condition \textup{(iii)} of Theorem~\ref{thm:criterion} holds on these balls with $h_j-C$ in place of $h_j$ and a smaller $r_0$.

For $v\in C^{0,\alpha}(\bar\Omega)$, we apply Theorem~\ref{thm:criterion} and Remark~\ref{rem:criterionexponents} with $\beta=\alpha$. If $\mu_r=0$, we apply Theorem~\ref{thm:purecriterion}. For $N=0$, we have $w=0$ and $H+v\le u\le H$ by inequality~\eqref{eq:sandwich}. The same proofs apply with $P=1$.
\end{proof}

The following example shows that the exponent $\eta$ in Theorem~\ref{thm:purecriterion} is sharp. The same upper bound on the exponent holds for some nonzero smooth densities outside the pole.

\begin{example}\label{ex:pureeta}
Let $\Omega=B(0,1)\subset\C^n$, $n\ge2$, $0<\eta<1$ and $a=(1/2,0,\ldots,0)$. We set
$$
 f(z)=|z_1|^\eta+\log|z_1-1/2|-2,\qquad H=\max\{f,-4\}.
$$
We have $f\in\PSH^-(\Omega)$ since $f\le\log(3/2)-1<0$. Moreover,
$$
 H(z)=\max\{|z_1|^\eta+\log\max\{|z_1-1/2|,e^{-4}\}-2,-4\}.
$$
Hence, $H\in C^{0,\eta}(\bar\Omega)$. Since $H$ depends only on $z_1$ and $n\ge2$, we have $(\ddc H)^n=0$ by decreasing smooth approximation in $z_1$. Thus $H$ is maximal.

We set
$$
 \psi(z)=\max\{f(z),\log|z-a|+|z|^2-6\}.
$$
Since $\log|z-a|+|z|^2-6<-4$ and $f(0)>-4$, we have $\psi\le H$ on $\Omega$ and $\psi=f=H$ in a neighborhood of $0$. Also,
$$
 \log|z-a|-6\le\psi(z)\le\log|z-a|\qquad(z\in\Omega).
$$
Since $f(1/2,1/4,0,\ldots,0)=-\infty$, on a sufficiently small ball $B$ about this point with $\bar B\subset\Omega\setminus\{0,a\}$ we have
$$
 \psi(z)=\log|z-a|+|z|^2-6,\qquad (\ddc\psi)^n\ge\omega_0^n.
$$
Let $\chi\in C_c^\infty(B)$ with $0\le\chi\le1$. Then $\chi\,\omega_0^n\le(\ddc(|z|^2-1))^n$. We apply Theorem~\ref{thm:localmodels} with $w_1(z)=\log|z-a|$ on $B(a,1/4)$. By inequality~\eqref{eq:sandwich}, the solution $u\in\F(\Omega,H)$ satisfies
\begin{align*}
 (\ddc u)^n&=\delta_a+\chi\,\omega_0^n,\qquad
 u(z)=\log|z-a|+O(1)\quad(z\to a),\\
 u&\le H,\qquad H(z)-u(z)\longrightarrow0\quad(z\to\partial\Omega).
\end{align*}
We have $\psi\in\E(\Omega)$ and $u(z)=\psi(z)+O(1)$ as $z\to a$. It thus follows from Lemma~3.2 of \cite{ACLR2025} and the estimate on $B$ that
$$
 (\ddc\psi)^n\ge\delta_a+\chi\,\omega_0^n=(\ddc u)^n .
$$
Since $u$ and $\psi$ are locally bounded off $a$, we have $u\le\psi+C_K$ on each compact $K\Subset\Omega$. By applying the comparison in Section~\ref{sec:cegrell} to $u\in\mathcal N(\Omega,H)$ and $\psi\le H$, we obtain $\psi\le u\le H$. Hence, $u=f$ in a neighborhood of $0$, and
$$
 u(t,0,\ldots,0)-u(0)=t^\eta+\log(1-2t)=t^\eta+o(t^\eta)
 \qquad(t\downarrow0).
$$
It follows that $u$ is not $C^{0,\gamma}$ in any neighborhood of $0$ for $\eta<\gamma\le1$.
\end{example}

\begin{remark}\label{rem:localestimates}
Inequality~\eqref{eq:modelaverage} alone does not imply that problem~\eqref{eq:prescribed} has a solution. Indeed, let $\Omega=B(0,1/2)$, $E=\{0\}$, $H=0$ and $\mu_r=0$. As in \cite[Example~5.1(2)]{Rashkovskii2022}, set
$$
 w_1(z)=\log|z|-\sqrt{-\log|z|}\quad(0<|z|<1/2),\qquad w_1(0)=-\infty .
$$
We have $w_1\in\E(\Omega)$ since $w_1$ is psh with an isolated pole. For $0<r=|z|<1/8$, we obtain
$$
 0\le\rho_{r^2}w_1(z)-w_1(z)
 \le\int_r^{r+r^2}\left(1+\frac1{2\sqrt{-\log t}}\right)\frac{dt}{t}
 \le Cr .
$$
Hence, inequality~\eqref{eq:modelaverage} holds with $U_1=B(0,1/3)$, $r_0=1/8$, $k=2$ and $h_1=0$.

Since $w_1$ is bounded outside every neighborhood of $0$, its residual function in \cite[Section~3]{Rashkovskii2022} coincides with $G_1$ in Lemma~\ref{lem:localgreen}. By \cite[the paragraph before Proposition~5.3]{Rashkovskii2022}, we have
$$
 G_1(z)=\log(2|z|),\qquad
 G_1(z)-w_1(z)=\log 2+\sqrt{-\log|z|}\longrightarrow+\infty\quad(z\to0).
$$
It follows from the proof of Theorem~\ref{thm:localmodels} that problem~\eqref{eq:prescribed} has no solution.
\end{remark}

\Needspace{12\baselineskip}
In the next example, the optimal exponent in inequality~\eqref{eq:extendfunctional} is $1/2$. We also construct two solutions with the same boundary values and the same Monge--Amp\`ere measure but different singularities at the origin.

\begin{example}\label{ex:irrationalweight}
On the unit bidisc in $\C^2$, we set
$$
 g(z)=\max\left\{\log|z_1|,\ \sqrt2\log|z_2|,\ \tfrac13\log|z_1z_2|\right\}.
$$
Since $g(|z_1|^t,|z_2|^t)=t g(z)$ for $t>0$, the psh function $g$ is an indicator with an isolated pole at $0$. Its diagram has consecutive vertices $(1,0)$, $(1/3,1/3)$ and $(0,\sqrt2)$. By Proposition~1(d) and Theorem~3 of \cite{Rashkovskii2000}, the mass at $0$ is twice the area of the complement of the diagram in $[0,\infty)^2$. Hence, we obtain
$$
 (\ddc g)^2
 =2\left(\frac12\cdot\frac13+\frac12\cdot\frac{\sqrt2}{3}\right)\delta_0
 =\frac{1+\sqrt2}{3}\delta_0 .
$$
In particular, $g$ is maximal off $0$. For $|z|<1$, we have
$$
 e^{3g(z)}=\max\{|z_1|^3,|z_2|^{3\sqrt2},|z_1z_2|\}
 \ge\max\{|z_1|,|z_2|\}^5\ge 2^{-5/2}|z|^5 .
$$
It follows that $g\in\E$ in a neighborhood of $0$. Since $e^{3g}$ is Lipschitz there, by applying Remark~\ref{rem:pointwisemodel} with $\lambda=1/3$, we obtain inequality~\eqref{eq:modelaverage} with $w_1=g$, $h_1=0$ and $k=5$.

On the coordinate axes, we have
$$
 g(t,0)=\log|t|,\qquad g(0,t)=\sqrt2\log|t|\qquad(0<|t|<1).
$$
If $g=\lambda\log\|F\|+O(1)$ as $z\to0$ for a holomorphic tuple $F=(f_1,\ldots,f_m)$ with an isolated zero at $0$ and $\lambda>0$, then
$$
 1=\lambda\min_j\operatorname{ord}_0 f_j(t,0),\qquad
 \sqrt2=\lambda\min_j\operatorname{ord}_0 f_j(0,t).
$$
The minima over the nonzero restrictions are positive integers, contrary to the irrationality of $\sqrt2$.

Let $\Omega=B(0,1)\subset\C^2$, $B_0=B(0,1/4)$ and $x=\operatorname{Re}(z_1+z_2)/\sqrt2$. We set
$$
 v(z)=\max\{5(|z|^2-1),\,|z|^2+|x|-3\},\qquad
 \mu_r=\1_{B_0}\ddc|x|\wedge\omega_0.
$$
Since $5(|z|^2-1)\le v\le0$, it follows from Proposition~\ref{prop:massorder} that $v\in\Ezero(\Omega)$. We have $v\in C^{0,1}(\bar\Omega)$ and, on $B_0$,
$$
 v=|z|^2+|x|-3,\qquad
 (\ddc v)^2=(\omega_0+\ddc|x|)^2\ge2\ddc|x|\wedge\omega_0.
$$
Thus $0<\mu_r(B_0)<\infty$ and $\mu_r\le(\ddc v)^2$ on $\Omega$. Indeed, $\ddc|x|\wedge\omega_0$ is a positive constant multiple of three-dimensional area on $\{x=0\}$.

We will prove that $1/2$ is the largest exponent in inequality~\eqref{eq:extendfunctional} for $\mu_r$. Let $\varphi,\psi\in\Ezero'$. By Corollary~\ref{lem:mixedmass} with $|z|^2-1$, we have
$$
 \int_\Omega\ddc(\varphi+\psi)\wedge\omega_0\le 2M(|z|^2-1)^{1/2}.
$$
By applying the integral estimate in \cite{CharabatiZeriahi2024} with $m=1$, zero boundary values and the Lipschitz potential $|x|$, we obtain
$$
 \int_\Omega|\varphi-\psi|\,d\mu_r
 \le\int_\Omega|\varphi-\psi|\,\ddc|x|\wedge\omega_0
 \le C\|\varphi-\psi\|_{L^1(dV)}^{1/2}.
$$

Conversely, suppose that inequality~\eqref{eq:extendfunctional} holds with exponent $\kappa$. For $0<t<1/4$, we have
$$
 0\le (|z|^2+t-3-v)_+\le(t-|x|)_+
$$
with equality on the right for $z\in B_0$. By Proposition~\ref{prop:massorder}, we have $M(\max\{v,|z|^2+t-3\})\le M(v)$. Since $\mu_r\le(\ddc v)^2$ vanishes on pluripolar sets, by applying the second assertion of Lemma~\ref{lem:functionalexplicit} with $M=M(v)$, we obtain
\begin{align*}
 t\mu_r(B_0)&=\int_\Omega(|z|^2+t-3-v)_+\,d\mu_r\\
 &\le C\left(\int_\Omega(t-|x|)_+\,dV\right)^\kappa
 \le C'\left(\int_{-t}^t(t-|x|)\,dx\right)^\kappa=C't^{2\kappa}.
\end{align*}
Since $\mu_r(B_0)>0$, it follows that $\kappa\le1/2$.

By applying Theorem~\ref{thm:localmodels} and Remark~\ref{rem:criterionexponents} with $H=0$, $\beta=1$ and $\kappa=1/2$, we obtain $u\in\F(\Omega)$ such that
$$
 \begin{gathered}
 (\ddc u)^2=\mu_r+\tfrac{1+\sqrt2}{3}\delta_0,\qquad u(z)=g(z)+O(1)\quad(z\to0),\\
 u\in C^{0,\gamma}_{\loc}(\Omega\setminus\{0\})\qquad(0<\gamma<1/3).
 \end{gathered}
$$
Since interchanging $z_1$ and $z_2$ preserves $\Omega$ and $\mu_r$, $u(z_2,z_1)$ has the same measure and boundary values as $u(z_1,z_2)$. However,
$$
 u(t,0)-u(0,t)=(1-\sqrt2)\log|t|+O(1)\longrightarrow+\infty\qquad(t\to0).
$$
\end{example}

Suppose that $n=1$ in Theorem~\ref{thm:criterion}. Let $B$ be a disc of radius $R$ with $3B\Subset\Omega\setminus E$. Since $\Delta u\le\Delta v$ on $3B$, it follows from Jensen's formula and radial integration that, for $z\in 2B$ and $0<r<R$,
$$
 0\le\rho_r u(z)-u(z)\le\rho_r v(z)-v(z)
 \le [v]_{C^{0,\alpha}(\bar\Omega)}r^\alpha .
$$
By applying Lemma~\ref{lem:localaverageholder} with $a=\alpha$ and $\lambda=0$ on a finite cover of $K\Subset\Omega\setminus E$, we obtain, for $x,y\in K$ and $r=|x-y|>0$ sufficiently small,
$$
 |u(x)-u(y)|\le C_K
 \begin{cases}
 r^\alpha,&0<\alpha<1,\\
 r\log(e/r),&\alpha=1.
 \end{cases}
$$

\Needspace{6\baselineskip}
We now show that both estimates are sharp even for a single logarithmic pole.

\begin{example}\label{ex:mixedendpoint}
Let $\mathbb D$ be the unit disc, $a=1/2$ and $G(z,t)=\log|(z-t)/(1-\bar t z)|$. We take $H=0$. For $0<\alpha<1$, set
$$
 v(z)=|z|^\alpha-1,\qquad u(z)=G(z,a)+v(z).
$$
We have $v\in C^{0,\alpha}(\overline{\mathbb D})$, $v|_{\partial\mathbb D}=0$ and $M(v)=\left.r\frac{d}{dr}(r^\alpha-1)\right|_{r=1}=\alpha$. Hence, $v\in\Ezero(\mathbb D)$ and $\ddc u=\delta_a+\ddc v$. Since $G(\cdot,a)$ is smooth in a neighborhood of $0$, we obtain
$$
 u(-r)-u(0)=r^\alpha+O(r)\qquad(r\downarrow0).
$$

For $\alpha=1$, set
$$
 v(z)=\max\{|\operatorname{Im}z|-2,\,3(|z|^2-1)\},\qquad
 u(z)=G(z,a)+\frac1\pi\int_0^{1/4} G(z,t)\,dt.
$$
Since $3(|z|^2-1)\le v\le0$, we have $v\in\Ezero(\mathbb D)$ by Proposition~\ref{prop:massorder}. Moreover, $v$ is Lipschitz and $v(z)=|\operatorname{Im}z|-2$ in a neighborhood of $[0,1/4]$. Hence, we obtain
$$
 \ddc u=\delta_a+\mu_r,\qquad
 \mu_r=\frac1\pi\1_{[0,1/4]}\,dt\le\ddc v .
$$
Indeed, $\ddc G(\cdot,t)=\delta_t$ and $\ddc|\operatorname{Im}z|=\pi^{-1}\,dt$, where $dt$ is arclength on $\mathbb R$.

Since $|1-tz|\le5/4$ and $|z-t|\ge|\operatorname{Re}z-t|$ for $z\in\mathbb D$ and $0\le t\le1/4$, we have
$$
 0\le-\int_0^{1/4}G(z,t)\,dt
 \le\int_{\operatorname{Re}z-1/4}^{\operatorname{Re}z}\log\frac{5}{4|s|}\,ds
 \le\int_{-5/4}^{5/4}\log\frac{5}{4|s|}\,ds=\frac52 .
$$
Thus $u-G(\cdot,a)$ is bounded in both cases. As $|z|\to1$, we have $G(z,t)\to0$ uniformly for $t\in[0,1/4]\cup\{a\}$. Hence, $E=\{a\}$ and boundary condition~\eqref{eq:boundary} holds. To verify condition \textup{(iii)}, we take $w_1=G(\cdot,a)$, $h_1=0$ and $U_1=B(a,1/3)$. By harmonicity on $\mathbb D\setminus\{a\}$, we have
$$
 u\le w_1,\qquad (\ddc u)(\{a\})=(\ddc w_1)(\{a\})=1,\qquad
 \rho_{|z-a|^2}w_1(z)=w_1(z)\quad(0<|z-a|<1/8).
$$

For $\alpha=1$, since $G(\cdot,a)$ and $\int_0^{1/4}\log|1-tz|\,dt$ are smooth in a neighborhood of $0$, we obtain
\begin{align*}
 u(-r)-u(0)
 &=\frac1\pi\int_0^{1/4}\log\frac{t+r}{t}\,dt+O(r)\\
 &=\frac1\pi\left[\left(\tfrac14+r\right)\log\left(\tfrac14+r\right)
 -\tfrac14\log\tfrac14-r\log r\right]+O(r)\\
 &=-\frac{r\log r}{\pi}+O(r)\qquad(r\downarrow0).
\end{align*}
Hence, $\displaystyle\lim_{r\downarrow0}\frac{u(-r)-u(0)}{r\log(e/r)}=\frac1\pi$, as desired.
\end{example}

\begin{proof}[Proof of Theorem~\ref{thm:analytic}]
For $N=0$, we apply the proof of Theorem~\ref{thm:localmodels} with $w=0$ and $P=1$. Suppose that $N\ge1$. For each $j$, choose a ball $U_j\Subset\Omega$ centered at $a_j$ such that $F_j$ is holomorphic in a neighborhood of $\bar U_j$,
$$
 Z(F_j)\cap\bar U_j=\{a_j\},\qquad \|F_j\|<1\quad\text{on }\bar U_j .
$$
We set $w_j=\lambda_j\log\|F_j\|$. Since $w_j$ is negative psh and locally bounded on $U_j\setminus\{a_j\}$, it follows from \cite[Theorems~1.1, 1.2 and~2.4]{Blocki2006} and the definition of $m_{a_j}(F_j)$ that
$$
 w_j\in\E(U_j),\qquad (\ddc w_j)^n(\{a_j\})=\lambda_j^n m_{a_j}(F_j).
$$

Let $g_j$ be $\lambda_j$ times the Green function on $U_j$ of the ideal generated by the components of $F_j$. By Theorem~2.7 of \cite{RashkovskiiSigurdssonAnalytic2005}, $g_j$ is maximal on $U_j\setminus\{a_j\}$. Since these generators are bounded on $U_j$, it follows from Theorem~2.8(1) of the same paper that
$$
 g_j=\lambda_j\log\|F_j\|+O(1)=w_j+O(1)\quad\text{locally on }U_j .
$$
Hence, $g_j$ is locally bounded on $U_j\setminus\{a_j\}$. By applying Theorem~\ref{thm:localmodels}, we obtain existence and uniqueness.

By the \L ojasiewicz inequality, the boundedness of $DF_j$ on $U_j$ and the finiteness of $E$, we may choose an integer $k\ge2$ and constants $c,L>0$ such that, for every $j$,
$$
 \|F_j(z)\|\ge c|z-a_j|^k,\qquad
 \big|\|F_j(x)\|-\|F_j(y)\|\big|\le L|x-y|,
 \qquad x,y,z\in U_j .
$$
Since $e^{w_j/\lambda_j}=\|F_j\|$, it follows from Remark~\ref{rem:pointwisemodel} that inequality~\eqref{eq:modelaverage} holds with $h_j=0$. By applying Theorem~\ref{thm:localmodels} and Remark~\ref{rem:criterionexponents} with $\beta=\alpha$, we obtain conclusion~\eqref{eq:analyticexponent}, as desired.
\end{proof}

\begin{proof}[Proof of Corollaries~\ref{cor:direct} and~\ref{cor:directlog}]
As in the proof of Theorem~\ref{thm:analytic}, we have $\lambda\log\|F\|-C\in\E(\Omega)$ for $C$ sufficiently large. By the definitions of $g$ and $m_a(F)$, we obtain
$$
 (\lambda\ddc\log\|F\|)^n=g\,dV+\lambda^n\sum_{a\in E}m_a(F)\delta_a.
$$

\smallskip\noindent\emph{Step 1.} We will prove that $g\in L^p(\Omega)$ for some $p>1$.
We write $DF=(\partial_1F,\ldots,\partial_nF)$ and denote by $J_I$ the determinant of the submatrix of $(F,DF)$ with rows indexed by $I\subset\{1,\ldots,m\}$, $|I|=n+1$. On $\Omega\setminus E$, we have
$$
 \left(\frac{\partial^2\log\|F\|^2}{\partial\bar z_j\partial z_k}\right)_{j,k}
 =\frac{(DF)^*DF}{\|F\|^2}
  -\frac{(DF)^*FF^*DF}{\|F\|^4}.
$$
By taking the Schur complement of the entry $\|F\|^2$ in the Gram matrix $(F,DF)^*(F,DF)$ and applying the Cauchy--Binet formula, we obtain
$$
 g=\frac{n!\lambda^n}{\pi^n}
 \frac{\det\big((F,DF)^*(F,DF)\big)}{\|F\|^{2(n+1)}}
 =\frac{n!\lambda^n}{\pi^n}
 \frac{\sum_I|J_I|^2}{\|F\|^{2(n+1)}}.
$$
If $m\le n$, we have $g=0$. If $E=\varnothing$, then $g$ is bounded on $\bar\Omega$.

Suppose that $m>n$ and $a\in E$. Choose a polydisc $Q\Subset\Omega$ centered at $a$ with $\|F\|<1$ on $Q$. Since $(\lambda\ddc\log\|F\|)^n$ is a Radon measure, we have
$$
 \int_Q\frac{|J_I|^2}{\|F\|^{2(n+1)}}\,dV\le C\int_Q g\,dV<\infty.
$$
After rescaling $Q$, we apply the strong openness theorem of Guan and Zhou \cite[Theorem~1.1]{GuanZhou2015} to each $J_I$ with weight $2(n+1)\log\|F\|$. Since $\|F\|<1$, we may take the minimum $p>1$ of the exponents over all $I$ and $a\in E$. On a smaller concentric polydisc $Q'$, we obtain
$$
 \int_{Q'}g^p\,dV
 \le C\sum_I\int_{Q'}\frac{|J_I|^2}{\|F\|^{2p(n+1)}}\,dV<\infty,
$$
since $(\sum_I|J_I|^2)^p\le C\sum_I|J_I|^2$ on $Q$. As $g$ is bounded outside these smaller polydiscs, we have $g\in L^p(\Omega)$.

\smallskip\noindent\emph{Step 2.} We will prove existence and uniqueness and estimate $u$ near the boundary.
By \cite[Theorem~3, p.~19]{Kolodziej1996}, there is $\psi\in\PSH(\Omega)\cap C(\bar\Omega)$ with $(\ddc\psi)^n=g\,dV$ and $\psi|_{\partial\Omega}=0$. Since $g\in L^1(\Omega)$ and $v\in\F(\Omega)\cap C(\bar\Omega)$, we have $\psi,v\in\Ezero(\Omega)$. By Corollary~\ref{lem:mixedmass} and positivity of the mixed products, we obtain
$$
 v+\psi\in\Ezero(\Omega),\qquad
 (\ddc(v+\psi))^n\ge(\ddc v)^n+g\,dV=:\mu_r .
$$
For $a_j\in E$, take $w_j=\lambda\log\|F\|$, the local model $g_j$ and the integer $k$ from the proof of Theorem~\ref{thm:analytic}. By applying the existence and uniqueness argument in the proof of Theorem~\ref{thm:localmodels} with $H=0$ and subsolution $v+\psi$, we obtain the unique solution $u\in\F(\Omega)$ with the prescribed singularities. If $E=\varnothing$, we take $w=0$.

It follows from inequality~\eqref{eq:sandwich} that $u$ is locally bounded off $E$ and has zero boundary values. In a neighborhood of each $a_j$, we have
$$
 u-C_j\le w_j,\qquad
 (\ddc u)^n(\{a_j\})=\lambda^n m_{a_j}(F)=(\ddc w_j)^n(\{a_j\})
$$
for some $C_j\ge0$. Since inequality~\eqref{eq:modelaverage} holds with $h_j=0$, we obtain condition \textup{(iii)} of Theorem~\ref{thm:criterion} with $h_j=-C_j$.

Set $\kappa=\kappa_n(\alpha)$ in general and $\kappa=1$ if $(\ddc v)^n=f\,dV$ with $f\in L^\infty(\Omega)$. Since $g$ is bounded near $\partial\Omega$, we have $\mu_r\le(\ddc v)^n+C\,dV$ there and $\mu_r\le C'\,dV$ in the second case. By Step~1 of the proof of Theorem~\ref{thm:criterion} with $H=0$ and $\kappa_n(\alpha)\le\alpha$, we obtain $0\le-u\le C d_\partial^\kappa$ near $\partial\Omega$, where we use $0$ in place of $v$ in the second case.

\smallskip\noindent\emph{Step 3.} We will apply inequality~\eqref{eq:averagecomparison} with $I=C\delta^{2\kappa}$.
For $z_0\in\Omega\setminus E$, choose $P,B$ as in Lemma~\ref{lem:polynomialregularization} with $k$ as in Step~2. If $E=\varnothing$, take $P=1$. By Step~2, we may take $\varepsilon=\delta$ and $t=C_0\delta^\kappa$ in formula~\eqref{eq:constantcomparison}.

For $a_j\in E$, it follows from condition~\eqref{eq:polyradius} and the choice of $k$ that
$$
 |P(z)|\le |z-a_j|^{2(n+1)k}\le C\|F(z)\|^{2(n+1)}
 \qquad(z\in U_j).
$$
Hence, $|P|g\le C$ on $\Omega\setminus E$ by Step~1. Since $\varphi=u$ on $Z(P)\cup(\Omega\setminus\Omega_{2\delta})$, by applying inequality~\eqref{eq:jensenerror} and Corollary~\ref{lem:mixedmass}, we obtain
$$
 \int_{\Omega\setminus E}(\varphi-u)(1+g)\,dV
 \le C\int_{\Omega_{2\delta}\setminus Z(P)}
       \frac{\varphi-u}{|P|}\,dV
 \le C'\delta^2(\Delta u)(\Omega)\le C''\delta^2.
$$
Since $u\le\varphi\le0$, we have $\varphi\in\F(\Omega)$ and $M(\varphi)\le M(u)$. In the first case, we apply inequality~\eqref{eq:measure} to $(\ddc v)^n$ with $M=1+M(u)$. In the second case, we use $(\ddc v)^n\le\|f\|_\infty\,dV$. Hence, we obtain
$$
 \int_{\Omega\setminus E}(\varphi-u)\,d\mu_r
 \le C\big(\|\varphi-u\|_{L^1(dV)}^\kappa+\delta^2\big)
 \le C'\delta^{2\kappa}.
$$
By Corollary~\ref{cor:capdomination}, $\mu_r$ satisfies inequality~\eqref{eq:stabilityexpcap} since $g\in L^p(\Omega)$ for some $p>1$. Set $r=c_B\delta$. By applying inequality~\eqref{eq:averagecomparison} with $I=C'\delta^{2\kappa}\le1$, we obtain on $2B$
\begin{align*}
 0\le\rho_r u-u
 &\le C_0\delta^\kappa+C\delta^{2\kappa/(n+1)}[\log(e/\delta)]^{n/(n+1)}\\
 &\le C_B r^{2\kappa/(n+1)}[\log(e/r)]^{n/(n+1)},
\end{align*}
since $2\kappa/(n+1)\le\kappa$ and $0<c_B\le1$.
For $0<\gamma<2\kappa/(n+1)$, the last expression is $o(r^\gamma)$. It thus follows from Lemma~\ref{lem:localaverageholder} that $u\in C^{0,\gamma}(B)$. If $n\ge2$, then $2\kappa/(n+1)<1$. By applying the same lemma with exponent $2\kappa/(n+1)$ and logarithmic power $n/(n+1)$ on a finite cover of $K$, we obtain inequality~\eqref{eq:directlog}, as desired.
\end{proof}

\Needspace{24\baselineskip}
We now compute the exact range of $p>1$ for a family of densities in Corollary~\ref{cor:direct}.

\begin{example}\label{ex:densityorders}
Let $\Omega$ be the unit ball in $\C^2$. For each integer $k\ge1$, we set
$$
 F_k(z)=(z_1^k,z_2,z_1^{k+1}),\qquad
 g_k\,dV=\1_{\Omega\setminus\{0\}}(\ddc\log\|F_k\|)^2.
$$
Since $\det(F_k,\partial_1F_k,\partial_2F_k)=-z_1^{2k}$, it follows from Step~1 of the proof of Corollaries~\ref{cor:direct} and~\ref{cor:directlog} that
$$
 g_k(z)=\frac{2}{\pi^2}
 \frac{|z_1|^{4k}}{(|z_1|^{2k}+|z_2|^2+|z_1|^{2k+2})^3},
 \qquad z\ne0 .
$$
Fix $p>1$ and let $0<r=|z_1|<1/2$. By setting $z_2=r^k\xi$ and applying the dominated convergence theorem, we obtain
\begin{align*}
 r^{2k(p-1)}\int_{|z_2|<1/2}g_k(z)^p\,dV(z_2)
 &=\left(\frac{2}{\pi^2}\right)^p
 \int_{|\xi|<1/(2r^k)}\frac{dV(\xi)}{(1+r^2+|\xi|^2)^{3p}}\\
 &\longrightarrow\left(\frac{2}{\pi^2}\right)^p\frac{\pi}{3p-1}
 \qquad(r\downarrow0).
\end{align*}
Since $g_k$ is bounded on $\Omega\setminus\{|z_1|<1/2,\ |z_2|<1/2\}$, it follows that
$$
 g_k\in L^p(\Omega)\quad\Longleftrightarrow\quad
 \int_0^{1/2}r^{1+2k(1-p)}\,dr<\infty
 \quad\Longleftrightarrow\quad p<1+\frac1k.
$$
Let $u_k$ be the solution in Corollary~\ref{cor:direct} for $F=F_k$, $\lambda=1$ and $v(z)=|z|^2-1$. Since $(\ddc v)^2=\omega_0^2$ has constant density, we have
$$
 u_k\in C^{0,\gamma}_{\loc}(\Omega\setminus\{0\})
 \qquad\text{for every }0<\gamma<2/3\text{ and every }k\ge1 .
$$
\end{example}

\Needspace{10\baselineskip}
\medskip
\noindent \textit{Acknowledgements.} This work was completed while the first author was visiting the Department of Mathematics at the National University of Singapore as a Visiting Senior Research Fellow under the Singapore Academies Southeast Asia Fellowship (SASEAF) Programme, within the project “Math, Sobolev Space” (Grant No. E-146-00-0039-01). The first author thanks the Department of Mathematics at NUS for its hospitality and the Singapore National Academy of Science (SNAS) and the National Research Foundation (NRF), Singapore, for financial support through the SASEAF Programme.

\smallskip
\noindent\textit{Declaration of generative AI and AI-assisted technologies in the manuscript preparation process.}\par\nobreak
\noindent The first author used ChatGPT (OpenAI) to help edit the English and \LaTeX, organize the proofs, check references and explore mathematical arguments. The tool suggested the construction in Example~\ref{ex:functionalsharpness} and assisted in deriving the boundary estimates in Lemma~\ref{lem:collarlocalization}. The authors are responsible for the arguments and the text of the manuscript.

\raggedbottom
\renewcommand{\bibliofont}{\fontsize{10}{12}\selectfont}

\end{document}